\documentclass[a4paper]{amsart}
\usepackage[utf8]{inputenc}
\usepackage[english]{babel}
\usepackage{amscd,amssymb}
\usepackage{amsmath}
\usepackage{amsthm}
\usepackage{graphicx}
\usepackage{fancybox}
\usepackage{amstext}
\usepackage{mathtools}
\usepackage{esint}
\usepackage[square,numbers]{natbib}
\usepackage{booktabs}
\usepackage[hidelinks]{hyperref}
\usepackage{comment}
\usepackage{tikz,pgfplots}
\usepackage{pgfplotstable}
\usepackage{subcaption}

\usepackage[noabbrev, capitalise, nameinlink]{cleveref}
\crefname{equation}{}{}
\crefname{assumption}{Assumption}{Assumptions}
\crefformat{equation}{\textup{#2(#1)#3}}

\newcounter{proofstep}
\crefname{proofstep}{Step}{Steps}
\Crefname{proofstep}{Step}{Steps}
\newcommand*{\proofstep}[1]{\refstepcounter{proofstep}\emph{Step \theproofstep\ (#1).}}
\newcommand*{\resetproofsteps}{\setcounter{proofstep}{0}}
\usepackage{mwe}
\usepackage{multirow}
\usepackage{standalone}

\usepackage{float}

\usepackage{dsfont}

\usepackage{pgf}
\pgfplotsset{compat=1.18}
\usepackage{lmodern}
\usepackage[dvipsnames]{xcolor}

\usepackage{aliascnt}
\newtheorem{theorem}{Theorem}[section]

\newaliascnt{corollary}{theorem}
\newtheorem{corollary}[corollary]{Corollary}
\aliascntresetthe{corollary}

\newaliascnt{lemma}{theorem}
\newtheorem{lemma}[lemma]{Lemma}
\aliascntresetthe{lemma}

\newaliascnt{example}{theorem}
\newtheorem{example}[example]{Example}
\aliascntresetthe{example}

\newaliascnt{proposition}{theorem}
\newtheorem{proposition}[proposition]{Proposition}
\aliascntresetthe{proposition}

\theoremstyle{definition}

\newaliascnt{definition}{theorem}

\aliascntresetthe{definition}

\newaliascnt{assumption}{theorem}
\newtheorem{assumption}[assumption]{Assumption}
\aliascntresetthe{assumption}

\theoremstyle{remark}

\newaliascnt{remark}{theorem}
\newtheorem{remark}[remark]{Remark}
\aliascntresetthe{remark}

\numberwithin{theorem}{section}
\numberwithin{equation}{section}
\numberwithin{figure}{section}
\numberwithin{table}{section}

\def\supp{\operatorname{supp}}
\def\with{\;\mid\;}

\DeclareMathOperator*{\argmin}{arg\,min}
\newcommand{\jump}[1]{{[\![ #1 ]\!]}}
\newcommand{\setNodeDir}{\ensuremath{\setNode_\textup D}}
\newcommand{\setNodeD}{\setNodeDir}
\newcommand{\uD}{\ensuremath{\vu_\mathrm{D}}}
\newcommand{\rD}{\ensuremath{\vr_\mathrm{D}}}

\renewcommand*{\vec}{\boldsymbol}

\newcommand*{\graph}{\ensuremath{\mathcal G}}
\newcommand*{\setEdge}{\ensuremath{\mathcal E}}
\newcommand*{\setNode}{\ensuremath{\mathcal N}}
\newcommand*{\edge}{\ensuremath{\mathfrak e}}
\newcommand{\dels}{\partial_{s}}
\newcommand{\R}{{\mathbb{R}}}

\newcommand*{\vu}{\ensuremath{\vec u}}
\newcommand*{\vr}{\ensuremath{\vec r}}
\newcommand*{\nvu}{\ensuremath{\underline{\vu}}}
\newcommand*{\nvr}{\ensuremath{\underline{\vr}}}
\newcommand*{\nvv}{\ensuremath{\underline{\vv}}}
\newcommand*{\nvs}{\ensuremath{\underline{\vs}}}

\newcommand*{\vf}{\ensuremath{\vec f}}

\newcommand*{\vv}{\ensuremath{\vec v}}
\newcommand*{\vs}{\ensuremath{\vec s}}

\newcommand*{\vue}{\ensuremath{\vu_\edge}}
\newcommand*{\vre}{\ensuremath{\vr_\edge}}

\title[Continuum limit of Timoshenko beam networks]{Continuum limit of Timoshenko beam networks}

\author[M.~Hauck, A.~M\aa lqvist, L.~Swoboda, and J.~W\"arneg\aa rd]{Moritz~Hauck$^*$, Axel~M\aa lqvist$^\dagger$, Lucia~Swoboda$^\dagger$, Johan~W\"arneg\aa rd$^\dagger$}
\address{$^*$ Institute for Applied and Numerical Mathematics, Karlsruhe Institute of Technology, Englerstr.~2, 76131 Karlsruhe, Germany}
\email{moritz.hauck@kit.edu}
\address{$^\dagger$ Department of Mathematical Sciences, Chalmers University of Technology \& University of Gothenburg, Chalmers Tvärgata 3, 412 96 Göteborg, Sweden}
\email{axel@chalmers.se, lucias@chalmers.se, johwarn@chalmers.se}

\hypersetup{
  pdftitle={Continuum limit of Timoshenko beam networks},
  pdfauthor={M. Hauck, A. M\aa lqvist, L. Swoboda, and J. W\"arneg\aa rd}
}

\date{\today}

\begin{document}

\begin{abstract}
We study the continuum limit of Timoshenko beam networks on random geometric graphs, a simplified model for fiber-based materials such as paper. The nodes are $k$ independent samples from a density on a three-dimensional domain, and all pairs of nodes within distance $\epsilon$ are joined by beams with identical fiber laws. A weight depending on the position and direction of each beam models spatially varying fiber orientations. We prove a pointwise consistency result for the graph operators, which identifies the limit as a heterogeneous, anisotropic linear Cosserat (micropolar) continuum. Convergence of the discrete solutions is shown variationally: the rescaled graph energies $\Gamma$-converge, and the discrete solutions converge almost surely to the solution of the Cosserat problem. This holds just above the connectivity threshold of the graph, i.e., for $\epsilon\gg(\log k/k)^{1/3}$. For smooth solutions and $\epsilon\gg(\log k/k)^{1/5}$, consistency and a discrete Poincar\'e inequality additionally yield a convergence rate. Numerical experiments illustrate the scaling regimes and the effect of spatially varying fiber orientations.

\end{abstract}


\maketitle

\section{Introduction}
Spatial network models represent fiber-based materials such as paperboard by one-dimensional Timoshenko beams on the edges of a graph, coupled through rigid joints at the nodes~\cite{Beamreview,Hauck2025}.
In paperboard, manufacturing aligns fibers preferentially along some directions (e.g., the machine direction) and distributes them non-uniformly in space, which makes the material anisotropic and heterogeneous. We assume that all fibers have the same mechanical properties, so that anisotropy and heterogeneity arise only from the fiber arrangement.
A natural question is which continuum such a network approximates as it becomes denser, 
i.e., as the number of nodes grows and the beams become shorter.
We study this question for a directionally weighted random geometric graph. This model captures random junction positions as well as spatially varying fiber orientations and is simple enough for a rigorous analysis of its continuum limit. We show that this limit is a heterogeneous, anisotropic Cosserat continuum and that the discrete solutions converge to the solution of the corresponding boundary value problem, even in the sparse regime just above the connectivity threshold of the graph.

Continuum limits of random geometric graphs are well understood for scalar problems, where two routes are established. On the one hand, the consistency route proves pointwise consistency of graph Laplacians with a weighted Laplace operator~\cite{Hein2005,Hein2007}, and convergence of solutions follows via the maximum principle~\cite{Calder2023}; 
for nonlinear graph $p$- and $\infty$-Laplacians, see~\cite{Calder2018,Calder2019,Bungert2023}.
On the other hand, the variational route proves $\Gamma$-convergence of graph total variation~\cite{GarcaTrillos2015}, graph cuts~\cite{Trillos2016}, and graph Dirichlet and $p$-Dirichlet energies~\cite{GarciaTrillos2018,Slepev2019} in the $TL^p$ framework.

Vector-valued energies on point clouds have only recently been studied. Almi et al.~\cite{Almi2026} prove $\Gamma$-convergence of a symmetric total variation, which models elasticity with linear growth and without rotational degrees of freedom. Other discrete-to-continuum results for elastic networks with random geometry concern stationary ergodic stochastic lattices with pair interactions~\cite{Alicandro2011,Blanc2006}; for lattices with random coefficients, see~\cite{Neukamm2018,Haberland2024}.

In mechanics, beam networks with rigid joints are described on the macroscale by Cosserat (micropolar) continua~\cite{Eringen1999}; see also~\cite{Neff2015}. For periodic beam lattices, such models are obtained by formal continualization or asymptotic homogenization~\cite{Kumar2004,DosReis2012,Alavi2022}, and a rigorous convergence rate is known for the triangular lattice~\cite{Chung2025}. For random networks, the available results are numerical: micropolar moduli are identified from periodized samples of randomly perturbed lattices~\cite{Ulloa2026} and from random fiber networks~\cite{Ostoja2002,Berkache2019,Mazouni2026}, complemented by the classical affine estimates of effective moduli~\cite{Cox1952}.

To our knowledge, no rigorous continuum limit is known for beam networks with rotational degrees of freedom on random geometries, in particular with random connectivity. This paper establishes such a limit for the following random network model: the nodes are $k$ independent samples from a density $\rho$ on a three-dimensional domain, and all pairs of nodes within distance $\epsilon$ are joined by straight Timoshenko beams obeying identical single-fiber constitutive laws. Each edge carries a directional fiber-density weight $\psi$ that depends on its midpoint and direction; the special case $\psi\equiv 1$ corresponds to the unweighted, isotropic network. Discretizing each beam by a single affine finite element yields graph operators, which give the net force and the net moment acting on each node.

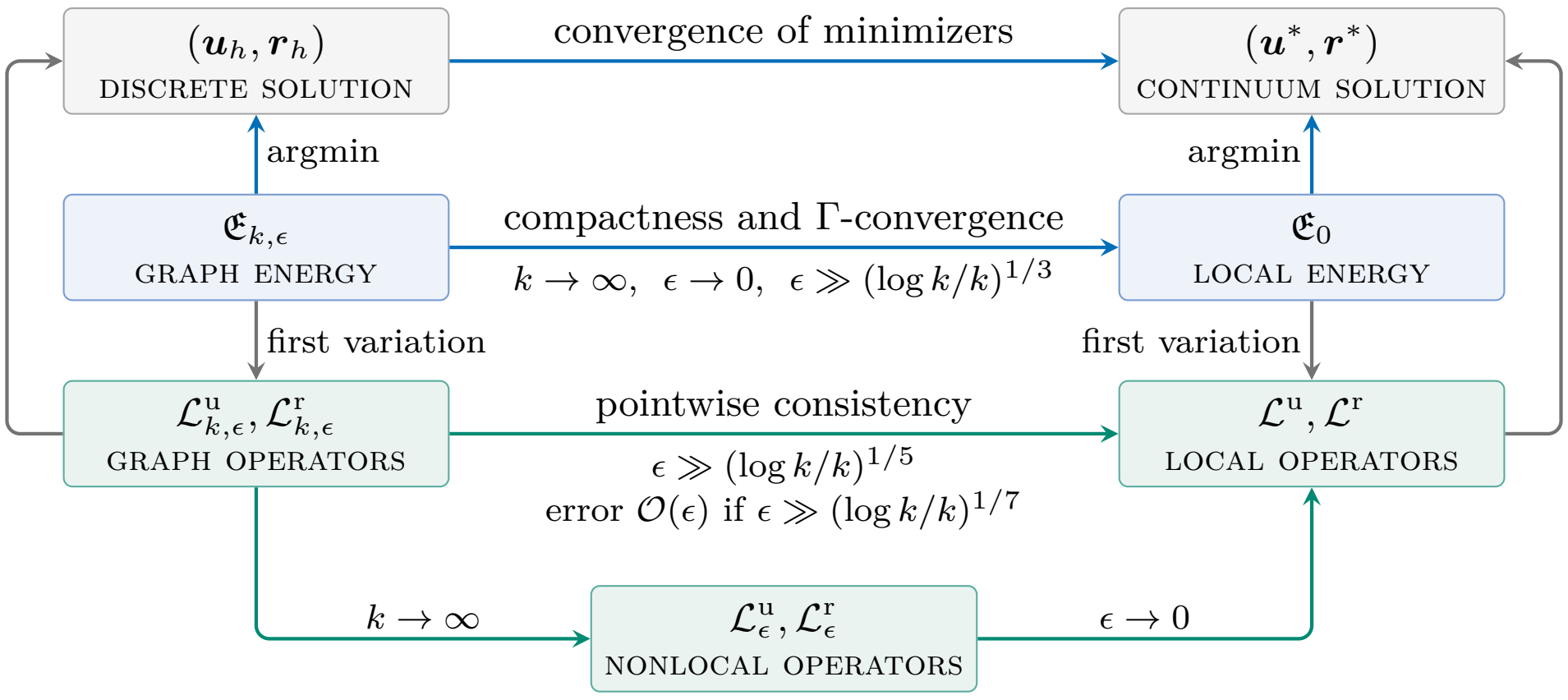
\begin{figure}[ht]
\centering
\begin{tikzpicture}[>=stealth,
every node/.style={inner sep=2pt, font=\small},
card/.style={draw=black!35, fill=black!4, rounded corners=2pt, inner sep=3pt, minimum width=31mm, minimum height=8.5mm, align=center},
ecard/.style={card, draw=NavyBlue!55, fill=NavyBlue!6},
ocard/.style={card, draw=PineGreen!60, fill=PineGreen!7},
var/.style={->, thick, NavyBlue},
con/.style={->, thick, PineGreen},
aux/.style={->, thick, black!55},
lim/.style={font=\footnotesize, align=center}]
\node[card]  (uh) at (2.05,3.0)  {$(\vu_h,\vr_h)$\\[-1pt]\footnotesize\textsc{discrete solution}};
\node[card]  (u)  at (10.55,3.0) {$(\vu^*,\vr^*)$\\[-1pt]\footnotesize\textsc{continuum solution}};
\node[ecard] (Ek) at (2.05,1.5)  {$\mathfrak E_{k,\epsilon}$\\[-1pt]\footnotesize\textsc{graph energy}};
\node[ecard] (E0) at (10.55,1.5) {$\mathfrak E_0$\\[-1pt]\footnotesize\textsc{local energy}};
\node[ocard] (Lk) at (2.05,0)    {$\mathcal L^\mathrm u_{k,\epsilon},\mathcal L^\mathrm r_{k,\epsilon}$\\[-1pt]\footnotesize\textsc{graph operators}};
\node[ocard] (L0) at (10.55,0)   {$\mathcal L^\mathrm u,\mathcal L^\mathrm r$\\[-1pt]\footnotesize\textsc{local operators}};
\node[ocard] (Le) at (6.3,-1.65)  {$\mathcal L^\mathrm u_\epsilon,\mathcal L^\mathrm r_\epsilon$\\[-1pt]\footnotesize\textsc{nonlocal operators}};
\draw[var] (uh) -- node[above, black] {convergence of minimizers} (u);
\draw[var] (Ek) -- node[above, black] {compactness and $\Gamma$-convergence} node[below, black, lim] {$k\to\infty$,\ \ $\epsilon\to0$,\ \ $\epsilon\gg(\log k/k)^{1/3}$} (E0);
\draw[var] (Ek) -- node[right, black, lim] {argmin} (uh);
\draw[var] (E0) -- node[left, black, lim] {argmin} (u);
\draw[aux] (Ek) -- node[right, black, lim] {first variation} (Lk);
\draw[aux] (E0) -- node[left, black, lim] {first variation} (L0);
\draw[con] (Lk) -- node[above, black] {pointwise consistency} node[below, black, lim] {$\epsilon\gg(\log k/k)^{1/5}$\\ error $\mathcal O(\epsilon)$ if $\epsilon\gg(\log k/k)^{1/7}$} (L0);
\draw[con, rounded corners=3pt] (Lk.south) |- node[pos=0.75, above, black, lim] {$k\to\infty$} (Le.west);
\draw[con, rounded corners=3pt] (Le.east) -| node[pos=0.25, above, black, lim] {$\epsilon\to0$} (L0.south);
\draw[aux, rounded corners=3pt] (Lk.west) -- ++(-0.45,0) |- (uh.west);
\draw[aux, rounded corners=3pt] (L0.east) -- ++(0.45,0) |- (u.east);
\end{tikzpicture}
\caption{The two routes to the continuum limit: the consistency route for the operators (green) and the variational route for the energies and the minimizers (blue).}
\label{fig:continuum-limit}
\end{figure}

We follow both routes for the beam network; see \cref{fig:continuum-limit}. On the one hand, the consistency route relates the graph to nonlocal operators as $k\to\infty$, followed by the local limit $\epsilon\to0$; it identifies the limit equations directly but requires smooth fields. On the other hand, the variational route uses $\Gamma$-convergence of energies, yields convergence of minimizers, and allows weaker notions of convergence.

Along the consistency route, we show that, applied to smooth displacement and rotation fields, the graph operators approximate the operators of a heterogeneous, anisotropic linear Cosserat (micropolar) continuum weighted by $\rho^2$ and $\psi$. With probability close to one, this holds in the consistency regime $\epsilon\gg(\log k/k)^{1/5}$, and the error is of order $\epsilon$ if $\epsilon\gg(\log k/k)^{1/7}$. Here, $a\gg b$ means that $b/a\to0$ as $k\to\infty$, where $\epsilon=\epsilon_k\to0$ depends on $k$. The analysis follows the expositions in~\cite{CalderCoV,BungertMartinet25}.
Since the fiber stiffnesses do not depend on $\epsilon$, the resistance to bending and twisting persists in the limit; this is why the limit is a Cosserat continuum rather than classical elasticity. 
If the bending and torsional stiffnesses instead scale like $\epsilon^2$ relative to the axial and shear stiffnesses, as for fibers with a fixed thickness-to-length ratio, this resistance vanishes in the limit, and one expects a classical Cauchy continuum. This distinction is known from asymptotic homogenization of periodic Cosserat media~\cite{Forest2001} and of particle models~\cite{Elias2026}; we do not consider the latter regime. With preferred fiber directions, symmetric strains generally also enter the moment balance, unlike in the isotropic case. In all regimes considered here, the expected node degree tends to infinity, and the limit is affine: the effective stresses are directional averages of the single-fiber laws, with no corrector, i.e., affine estimates in the sense of~\cite{Cox1952} that are exact in the limit. Bounded-degree networks, where non-affine deformations can persist, are excluded.

Since the vector-valued graph operators satisfy no maximum principle, consistency alone does not yield convergence of the discrete solutions. Along the variational route, we therefore prove $\Gamma$-convergence of the rescaled graph energies. Together with a compactness result, this shows that the discrete solutions converge almost surely to the solution of the limiting Cosserat problem whenever $\epsilon\gg(\log k/k)^{1/3}$, i.e., just above the connectivity threshold of the graph. The main differences from the scalar theory lie in the compactness, where the shear stiffness of the beams replaces a nonlocal Korn inequality, and in the lower bound, where the direction-dependent stiffness, the orientation weight, and the rotations produce additional error terms. In the consistency regime, a discrete Poincar\'e inequality takes the role of the maximum principle and yields a convergence rate for smooth solutions; cf.\ the quantitative variational theory in~\cite[Sec.~5.5]{CalderCoV} and~\cite{Burago2014,GarciaTrillos2022,Bungert2024}.
Numerical experiments in three dimensions complement the analysis. For a manufactured solution, they separate the sampling error and the bias in the consistency estimate and show that energies and solutions still converge in sparse regimes where pointwise consistency fails. For a two-ply bar with opposite fiber orientations, the network twists under axial extension, as predicted by the limiting Cosserat continuum.

The rest of the paper is organized as follows.
\Cref{sec:modelproblem} introduces the beam network and its discretization. \Cref{sec:formal-limit} proves discrete-to-nonlocal and nonlocal-to-local consistency and identifies the anisotropic Cosserat limit. \Cref{sec:gamma} establishes $\Gamma$-convergence, almost-sure convergence of the discrete minimizers, and a convergence rate. \Cref{sec:numerics} presents the numerical experiments.

\section{Problem setting} \label{sec:modelproblem}

In this section, we define the graph, the beam network, and its discretization.

\subsection{Random geometric graphs and orientation weights} \label{sec:geometry}
\begin{figure}[t]
    \centering
    \begin{subfigure}[b]{0.44\linewidth}
        \centering
        \begin{tikzpicture}
            \node[anchor=south west, inner sep=0] (img) at (0,0)
                {\includegraphics[width=4.6cm]{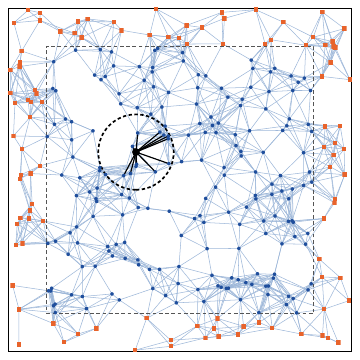}};
            \begin{scope}[x={(img.south east)}, y={(img.north west)}]
                \node[fill=white, fill opacity=0.85, text opacity=1, inner sep=1pt, font=\small]
                    at (0.378, 0.735) {$B_\epsilon(\vec x)$};
                \node[anchor=east, fill=white, fill opacity=0.85, text opacity=1, inner sep=1pt, font=\small] at (0.366, 0.578) {$\vec x$};
                \draw[<->, >=stealth, black!60] (0.871, 0.310) -- (0.976, 0.310);
                \node[above=1.5pt, fill=white, fill opacity=0.85, text opacity=1, inner sep=0.3pt, font=\scriptsize]
                at (0.924, 0.310) {$\epsilon$};
            \end{scope}
        \end{tikzpicture}
        \caption{}\label{fig:setting-graph}
    \end{subfigure}\hfill
    \begin{subfigure}[b]{0.52\linewidth}
        \centering
        \begin{tikzpicture}[>=stealth, font=\small]
            \draw[gray] (0,0) -- (4.6,1.1);
            \fill[gray] (0,0) circle (1.2pt) (4.6,1.1) circle (1.2pt);
            \node[below left=-1pt] at (0,0) {$\vec x$};
            \node[below right=-1pt] at (4.6,1.1) {$\vec y$};
            \draw[->, thick] (1.61,0.385) -- (2.39,0.571) node[below right=-2pt] {$\vec i_\edge$};
            \node[gray, below=1pt] at (3.4,0.813) {$h_\edge$};
            \draw[->] (0,0) -- (0.35,0.75) node[midway, left] {$\vu(\vec x)$};
            \draw[->] (4.6,1.1) -- (4.9,2.05);
            \node at (5.25,1.3) {$\vu(\vec y)$};
            \draw[very thick, NavyBlue] (0.35,0.75) .. controls (1.927,0.776) and (3.548,1.239) .. (4.9,2.05);
            \draw[NavyBlue, dashed] (0.35,0.75) -- (4.9,2.05);
            \draw[black!55, dashed] (0.35,0.75) ++(103.45:0.7) -- ++(-76.55:1.4);
            \draw[black!55, dashed] (4.9,2.05) ++(103.45:0.7) -- ++(-76.55:1.4);
            \draw[red, thick] (0.35,0.75) ++(113.45:0.7) -- ++(-66.55:1.4);
            \draw[red, thick] (4.9,2.05) ++(143.45:0.7) -- ++(-36.55:1.4);
            \draw[red, ->] (0.35,0.75) ++(103.45:0.58) arc[start angle=103.45, end angle=113.45, radius=0.58];
            \draw[red, ->] (4.9,2.05) ++(103.45:0.58) arc[start angle=103.45, end angle=143.45, radius=0.58];
            \node[red] at (0.06,1.68) {$\vr(\vec x)$};
            \node[red] at (4.36,2.9) {$\vr(\vec y)$};
        \end{tikzpicture}
        \caption{}\label{fig:setting-edge}
    \end{subfigure}
    \caption{Planar illustration of the setting. \subref{fig:setting-graph}~A random geometric graph with $k=300$ nodes and $\epsilon=0.11$ in $\Omega=(0,1)^2$; squares mark the Dirichlet nodes within distance $\epsilon$ of $\partial\Omega$, and a node $\vec x$ is joined to all nodes in $B_\epsilon(\vec x)$. \subref{fig:setting-edge}~An edge $\edge=(\vec x,\vec y)$ of length $h_\edge$ with tangent $\vec i_\edge$; the endpoints are displaced by $\vu(\vec x)$ and $\vu(\vec y)$, and the cross-sections (red) rotate by $\vr(\vec x)$ and $\vr(\vec y)$.}
    \label{fig:setting}
\end{figure}
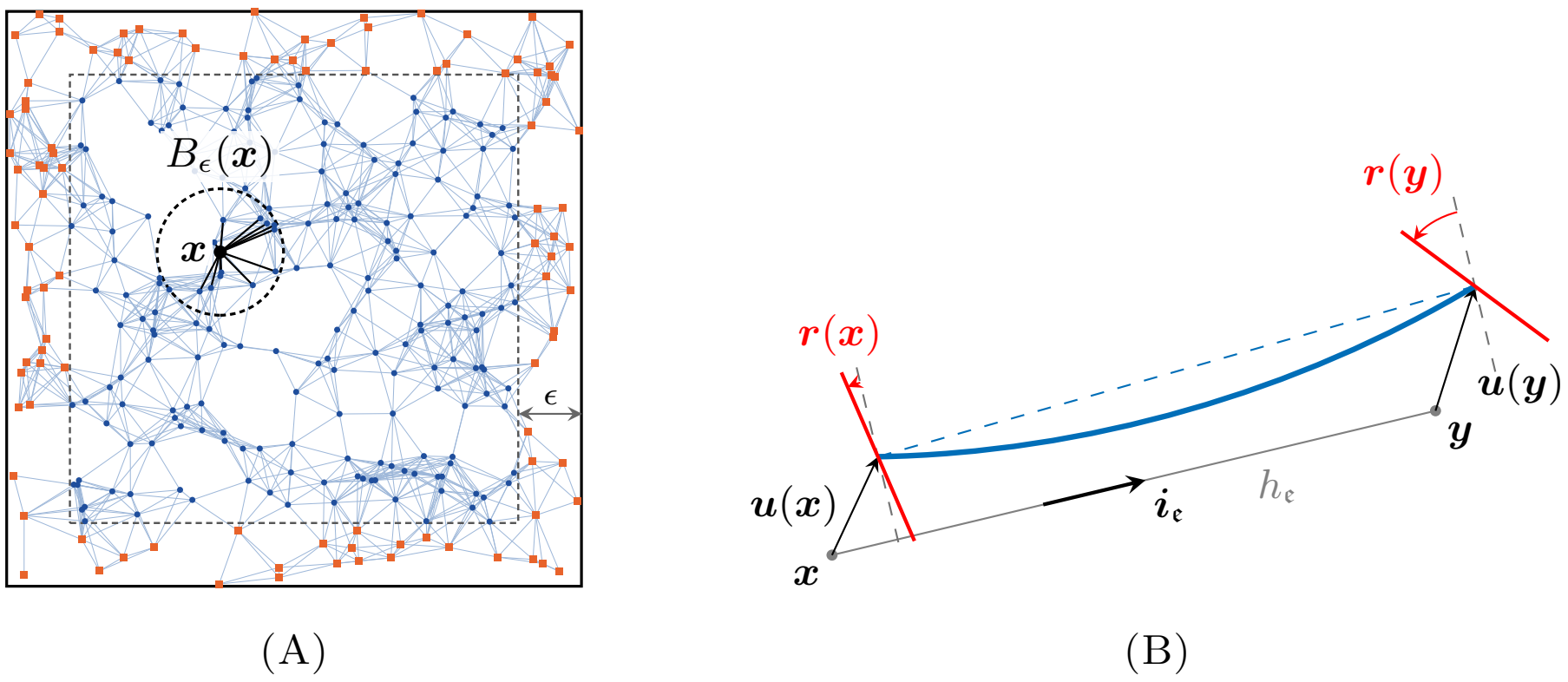

The network is described by a random geometric graph $\graph=(\setNode,\setEdge)$ in a bounded Lipschitz domain $\Omega\subset\R^3$, whose nodes represent fiber junctions and whose edges represent straight fiber segments. For $k\in\mathbb N$, the nodes are $\setNode\coloneqq\{\vec X_1,\ldots,\vec X_k\}$, where $\vec X_1,\vec X_2,\ldots$ are i.i.d.\ samples from a probability density $\rho\in \mathcal C^2(\overline\Omega)$ with $\rho_\mathrm{min} \leq\rho \leq \rho_\mathrm{max}$ on $\Omega$ for constants $0<\rho_\mathrm{min}\leq \rho_\mathrm{max}<\infty$.
We identify each node with its position and denote nodes by $\vec x,\vec y\in\setNode$.
For a connectivity radius $0<\epsilon\leq 1$, two distinct nodes $\vec x,\vec y\in\setNode$ are joined by a straight edge $\edge\in\setEdge$ whenever $|\vec y-\vec x|\leq\epsilon$. Depending on the context, we write $\graph$ or $\graph_{k,\epsilon}$, and likewise for all derived quantities.
Since $\Omega\subset\R^3$, two edges almost surely intersect at most in a common endpoint; in the planar illustration of \cref{fig:setting}, edges may also cross elsewhere.
We assume that $\graph$ is connected. Otherwise, we restrict to its largest connected component and assume that it contains Dirichlet nodes (see \cref{sec:gov_equations}). This does not affect the graph operators in \cref{sec:formal-limit}, since all neighbors of a node lie in its component.

The order of the endpoints of an edge $\edge=(\vec x,\vec y)$ is fixed and determines its orientation. For distinct points $\vec x,\vec y\in\R^3$, we write $\vec m_{\vec x\vec y}\coloneqq\frac12(\vec x+\vec y)$ for their midpoint and $\vec i_{\vec x\vec y}\coloneqq(\vec y-\vec x)/|\vec y-\vec x|$ for the unit vector from $\vec x$ to $\vec y$. The edge has length $h_\edge\coloneqq|\vec y-\vec x|$, midpoint $\vec m_\edge\coloneqq\vec m_{\vec x\vec y}$, and unit tangent $\vec i_\edge\coloneqq\vec i_{\vec x\vec y}$, and it is parametrized by the arc length $s \in[0,h_\edge]$, measured from its initial point $\vec x$. We denote the network domain and the incidence set by
\begin{align*}
    \Sigma \coloneqq \bigcup_{\edge \in \setEdge} \overline{\edge},
    \qquad
    \mathcal I \coloneqq \{ (\edge, \vec x) \in \setEdge \times \setNode \with \vec x \text{ is an endpoint of } \edge \}.
\end{align*}
Functions $v$ on $\Sigma$ are understood edgewise, with restrictions $v_\edge\coloneqq v|_\edge$. We write $\vec i\colon\Sigma\to\R^3$ for the edgewise constant tangent field with $\vec i|_\edge=\vec i_\edge$.
For $\vec x,\vec y\in\overline\Omega$ with $|\vec y-\vec x|\leq 1$, the midpoint $\vec m_{\vec x\vec y}$ lies in $U\coloneqq\{\vec x\in\R^3\with\operatorname{dist}(\vec x,\Omega)<1\}$, but not necessarily in $\overline\Omega$, since $\Omega$ need not be convex. 

We describe the fiber orientation by a continuous weight $\psi\colon\overline U\times\mathbb S^2\to\R$ that is even in direction, i.e., $\psi(\vec x,-\vec i)=\psi(\vec x,\vec i)$, and uniformly bounded above and below, i.e., there are constants $\psi_\mathrm{min},\psi_\mathrm{max}$ with
\begin{equation}\label{eq:aniso-bounds}
    0<\psi_\mathrm{min}\leq\psi(\vec x,\vec i)\leq\psi_\mathrm{max}<\infty
    \qquad\text{for all }(\vec x,\vec i)\in\overline U\times\mathbb S^2.
\end{equation}

\begin{figure}
    \centering
    \includegraphics[width=1.\linewidth]{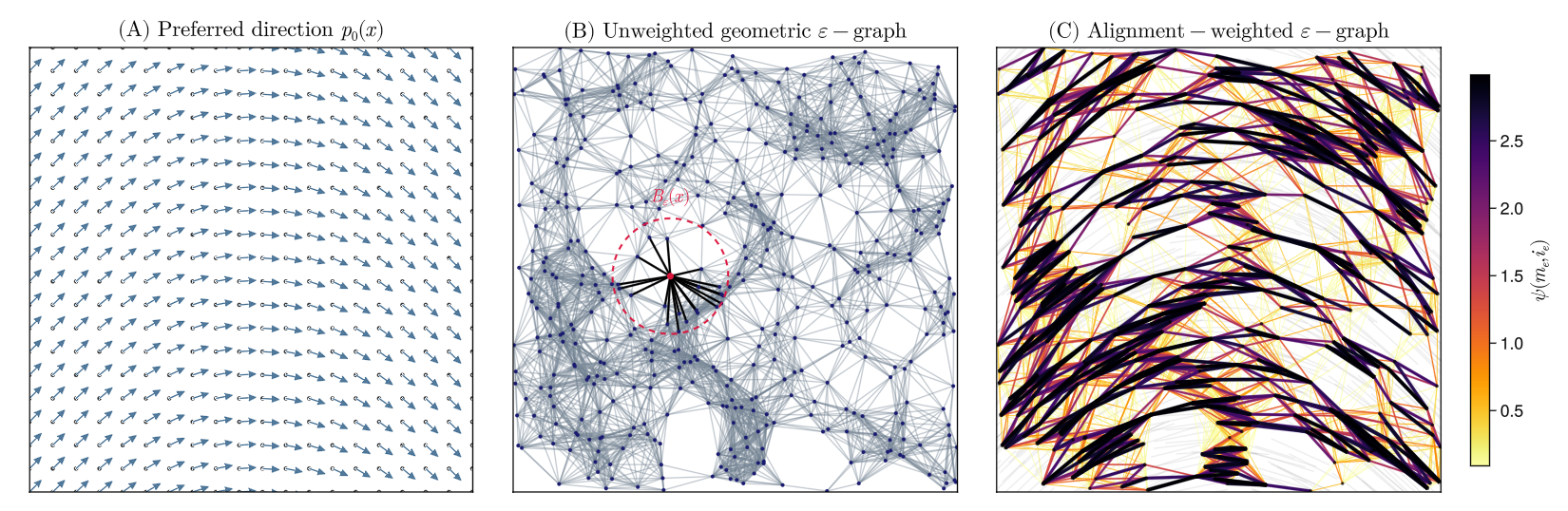}
    \caption{Physical interpretation of the orientation weight $\psi$ in two dimensions.
    (A)~An underlying fiber network has the preferred orientation $\vec p_0=(\cos\theta_0,\sin\theta_0)$ with $\theta_0(\vec x)=(\pi/4)\cos(\pi x_1)$, and the weight $\psi$ is an axial von Mises distribution $\psi(\vec x,\vec i)\propto\exp\big(\kappa(\vec i\cdot\vec p_0(\vec x))^2\big)$.
    (B)~Unweighted geometric $\epsilon$-graph on a uniformly sampled point cloud, highlighting the connectivity neighborhood $B_\epsilon(\vec x)$ of a node $\vec x$.
    (C)~Weighted $\epsilon$-graph superimposed on the underlying fibers (faint gray): edge color and thickness indicate $\psi(\vec m_\edge,\vec i_\edge)$, with $\kappa=3.5$.}
\label{fig:psi-interpretation}
\end{figure}

As connectivity depends only on Euclidean distance, the unweighted $\epsilon$-graph is locally isotropic and cannot capture fiber directionality. To recover the anisotropy of a physical microstructure while preserving the simple topology of the $\epsilon$-graph, we weight each edge $\edge$ by its alignment with a prescribed fiber orientation field at its midpoint $\vec m_\edge$. Beams aligned with the local fiber direction receive larger weights.

\Cref{fig:psi-interpretation} illustrates this construction in the plane for a uniform node density $\rho$. 
For real or measured microstructures where no closed-form distribution is known,~$\psi$ may instead be recovered from experimental data. In this surrogate model, $\rho$ encodes the spatial distribution of junctions and $\epsilon$ sets the interaction radius, while $\psi$ transfers the directional structure of the physical fibers onto the $\epsilon$-graph.

Each edge $\edge\in\setEdge$ receives the weight $\psi_\edge\coloneqq\psi(\vec m_\edge,\vec i_\edge)$, which scales its contribution to the force and moment balances, the elastic energy, and the loads. For integer $\psi_\edge$, this is equivalent to $\psi_\edge$ identical beams in parallel, so $\psi_\edge$ acts as a local fiber density. The weight $\psi_\edge$ is independent of the edge orientation, since $\vec m_\edge$ is symmetric in the endpoints and $\psi$ is even in direction. On $\Sigma$, we view $\psi$ as the edgewise constant field with $\psi|_\edge=\psi_\edge$. For $\vec x\in\overline\Omega$, we denote the directional integral of $\psi$ by
\begin{equation}\label{eq:psi-bar}
    \bar\psi(\vec x)\coloneqq\int_{\mathbb S^2}\psi(\vec x,\vec i)\,\mathrm d\vec i.
\end{equation}
Setting $\psi\equiv 1$ recovers the unweighted, isotropic network (with $\bar\psi\equiv 4\pi$, the area of $\mathbb S^2$). More generally, if $\bar\psi\equiv 4\pi$, i.e., $\psi$ has mean one over all directions, then $\rho$ alone determines the fiber density, and $\psi$ only redistributes fibers among directions.

\subsection{Timoshenko beam network} \label{sec:gov_equations}
Each edge is a linearly elastic Timoshenko beam~\cite{Timoshenko1921}, whose cross-sections remain rigid in their own plane but may rotate relative to the beam axis. The single-fiber stiffness depends only on the beam direction and is described by material tensors $\vec C_\mathrm u,\vec C_\mathrm r\colon\mathbb S^2\to\R^{3\times3}_\mathrm{sym}$ that are \emph{even}, i.e., $\vec C_\bullet(-\vec i)=\vec C_\bullet(\vec i)$, where $\vec i\in\mathbb S^2$ denotes a generic direction. They are uniformly bounded and positive definite, i.e., there are constants $0<c_{\bullet,\mathrm{min}}\leq c_{\bullet,\mathrm{max}}$ with
\begin{align}\label{eq:boundCnm}
    c_{\bullet,\mathrm{min}}|\vec \xi|^2 \leq \vec\xi^\top   \vec C_\bullet(\vec i) \vec \xi \leq c_{\bullet,\mathrm{max}}|\vec \xi|^2
    \qquad\text{for all }\vec\xi\in\R^3,\ \vec i\in\mathbb S^2,\ \bullet\in\{\mathrm{u,r}\}.
\end{align}
On an edge $\edge$, we abbreviate $\vec C_\bullet\coloneqq\vec C_\bullet(\vec i_\edge)$. Typical examples, with axial, shear, torsional, and bending stiffnesses $c_\mathrm a,c_\mathrm s,c_\mathrm t,c_\mathrm b>0$, are the fiber laws
\begin{align}\label{eq:fiber-laws}
    \vec C_\mathrm u(\vec i)=c_\mathrm a\,\vec i\otimes\vec i+c_\mathrm s(\vec I-\vec i\otimes\vec i),
    \qquad
    \vec C_\mathrm r(\vec i)=c_\mathrm t\,\vec i\otimes\vec i+c_\mathrm b(\vec I-\vec i\otimes\vec i).
\end{align}

\begin{subequations}\label{eq:network-problem}
The displacement $\vu\colon\Sigma\to\R^3$ and the rotation $\vr\colon\Sigma\to\R^3$ of the network define the edgewise strain and curvature
\begin{align}\label{eq:edge-strains}
    \vec\gamma\coloneqq\dels\vu+\vec i\times\vr,
    \qquad
    \vec\kappa\coloneqq\dels\vr,
\end{align}
where $\dels$ denotes the arc-length derivative. On each edge, $\vu$ and $\vr$ satisfy the standard single-fiber Timoshenko beam equations
\begin{align}\label{eq:edge-odes}
    -\dels\big(\vec C_\mathrm u\vec\gamma\big)=\vf_\mathrm u,
    \qquad
    -\dels\big(\vec C_\mathrm r\vec\kappa\big)-\vec i\times\vec C_\mathrm u\vec\gamma=\vf_\mathrm r;
\end{align}
see, e.g.,~\cite{Dym2013}. Here, $\vf_\mathrm u,\vf_\mathrm r\colon\Sigma\to\R^3$ are given distributed forces and moments per unit length, and $\vec C_\mathrm u\vec\gamma$ and $\vec C_\mathrm r\vec\kappa$ are the single-fiber force and moment resultants. The edges are coupled by rigid joints. At a nonempty set of Dirichlet nodes $\setNodeDir\subset\setNode$, e.g., the nodes within distance $\epsilon$ of $\partial\Omega$, we prescribe data \mbox{$\uD,\rD\colon\setNodeDir\to\R^3$},
\begin{equation}\label{eq:timo_dir}
    \vu(\vec x) = \uD(\vec x), \qquad \vr(\vec x) = \rD(\vec x), \qquad \vec x \in\setNodeDir.
\end{equation}
At all other nodes $\vec x\in\setNode\setminus\setNodeDir$, the \emph{continuity conditions} require that displacements and rotations agree for all edges $\edge,\edge'$ incident to $\vec x$,
\begin{equation}\label{EQ:timo_cont_hybrid}
    \vue(\vec x) = \vu_{\edge'}(\vec x), \qquad \vre(\vec x) = \vr_{\edge'}(\vec x).
\end{equation}
The \emph{balance conditions} enforce equilibrium of the $\psi$-weighted resultant forces and moments at these nodes. To state them, we assign to each edge $\edge$ and each of its endpoints $\vec x$ the sign $\nu_\edge(\vec x)\coloneqq+1$ if $\vec i_\edge$ points towards $\vec x$, and $\nu_\edge(\vec x)\coloneqq-1$ otherwise. The jump of an edgewise defined function $\vec w$ is the signed sum of its traces,
\[
    \jump{\vec w\,\nu}(\vec x) \coloneqq \sum_{\edge\colon(\edge,\vec x)\in\mathcal I}\vec w_\edge(\vec x)\,\nu_\edge(\vec x),
\]
and the balance conditions read
\begin{equation}\label{eq:balance}
    \jump{\psi\vec C_\mathrm u\vec\gamma\,\nu}(\vec x) = \vec 0, \qquad \jump{\psi\vec C_\mathrm r\vec\kappa\,\nu}(\vec x) = \vec 0.
\end{equation}
\end{subequations}

For a variational formulation, we use the space of continuous, edgewise $H^1$ fields
\begin{align*}V\coloneqq\big\{\vv\in \mathcal C^0(\Sigma;\R^3) \;\big|\; \vv_\edge\in H^1(\edge;\R^3)\text{ for all }\edge\in\setEdge\big\}.
\end{align*}
Accounting for the directional edge weight $\psi$, we define for $\vu,\vr\in V$ the \emph{elastic energy} and the \emph{potential energy}
\begin{align}
    \mathfrak E(\vu,\vr)&\coloneqq\frac12\int_\Sigma\psi\big(\vec\gamma^\top\vec C_\mathrm u\vec\gamma+\vec\kappa^\top\vec C_\mathrm r\vec\kappa\big)\,\mathrm ds,\label{eq:energy}\\
    \Pi(\vu,\vr)&\coloneqq\mathfrak E(\vu,\vr)-\int_\Sigma\psi\big(\vf_\mathrm u\cdot\vu+\vf_\mathrm r\cdot\vr\big)\,\mathrm ds, \label{eq:potential}
\end{align}
where $\mathrm ds$ is the arc-length measure on $\Sigma$.
The variational formulation of \cref{eq:network-problem} reads
\begin{align}\label{eq:min-problem}
    (\vu,\vr)=\argmin\big\{\Pi(\vv,\vs) \;\big|\; \vv,\vs\in V,\ \vv=\uD\text{ and }\vs=\rD\text{ on }\setNodeDir\big\}.
\end{align}
The Euler--Lagrange equations of \cref{eq:min-problem} are the weak form of \cref{eq:network-problem}: the continuity conditions \cref{EQ:timo_cont_hybrid} are imposed through $V$, and the balance conditions \cref{eq:balance} are natural, i.e., they arise from the first variation of $\Pi$ by edgewise integration by parts. Hence, for sufficiently regular fields, \cref{eq:network-problem} and \cref{eq:min-problem} are equivalent. Since $\psi_\edge>0$ is constant along each edge, it cancels from the edgewise equations \cref{eq:edge-odes} but weights the nodal balances \cref{eq:balance}. Problem \cref{eq:min-problem} has a unique solution. Existence follows from~\cite[Thm.~2.2]{Beamreview} after lifting the Dirichlet data. Uniqueness follows from the strict convexity of $\Pi$ on the convex admissible set: \cref{eq:aniso-bounds,eq:boundCnm}, the connectedness of $\graph$, and $\setNodeDir\neq\emptyset$ rule out rigid body motions.

\subsection{Discrete problem} \label{sec:discrete-energy}
Discretizing with edgewise affine fields turns the problem \cref{eq:min-problem} on the metric graph $\Sigma$ into a problem on the discrete graph $\graph$, i.e., one that depends only on the nodal values. Let
\begin{align*}V_h\coloneqq\big\{\vv\in V \;\big|\; \vv_\edge\text{ is affine for all }\edge\in\setEdge\big\}\subset V.
\end{align*}
Indeed, with the hat functions $\varphi_{\vec x}$, $\vec x\in\setNode$, as nodal basis, $\vu_h=\sum_{\vec x\in\setNode}\vu_h(\vec x)\,\varphi_{\vec x}$ for $\vu_h\in V_h$, and likewise for $\vr_h$.
We define the strains $\vec\gamma_h\coloneqq\dels\vu_h+\vec i\times\vr_h$ and $\vec\kappa_h\coloneqq\dels\vr_h$.
On each edge, the strain $\vec\gamma_h$ is affine and the curvature $\vec\kappa_h$ is constant. We integrate the $\vec\gamma$-part of \cref{eq:energy} (stretching and shear) at $(\vu_h,\vr_h)$ by the midpoint rule, a reduced integration that avoids shear locking~\cite{Prathap1982}, and the $\vec\kappa$-part (torsion and bending) exactly.
On an edge $\edge=(\vec x,\vec y)$, the strain at the midpoint $s=h_\edge/2$ and the constant curvature are the \emph{discrete strains}
\begin{align}\label{eq:edge-discrete-strains}
    \vec\gamma^\mathrm d_\edge \coloneqq\frac{\vu_h(\vec y)-\vu_h(\vec x)}{h_\edge}+\vec i_\edge\times\frac{\vr_h(\vec x)+\vr_h(\vec y)}{2},\qquad
    \vec\kappa^\mathrm d_\edge \coloneqq\frac{\vr_h(\vec y)-\vr_h(\vec x)}{h_\edge}.
\end{align}
This gives the \emph{discrete elastic energy} and, as in \cref{eq:potential}, the \emph{discrete potential energy}
\begin{align}
    \mathfrak E^\mathrm d(\vu_h,\vr_h)&\coloneqq\sum_{\edge\in\setEdge}\frac{h_\edge}{2}\,\psi_\edge\big((\vec\gamma^\mathrm d_\edge)^\top\vec C_\mathrm u\vec\gamma^\mathrm d_\edge+(\vec\kappa^\mathrm d_\edge)^\top\vec C_\mathrm r\vec\kappa^\mathrm d_\edge\big),\label{eq:discrete-energy}\\
    \Pi^\mathrm d(\vu_h,\vr_h)&\coloneqq\mathfrak E^\mathrm d(\vu_h,\vr_h)-\int_\Sigma\psi\big(\vf_\mathrm u\cdot\vu_h+\vf_\mathrm r\cdot\vr_h\big)\,\mathrm ds.\label{eq:discrete-potential}
\end{align}
In analogy to \cref{eq:min-problem}, the discrete solution is the minimizer
\begin{align}\label{eq:discrete-min-problem}
    (\vu_h,\vr_h)=\argmin\big\{\Pi^\mathrm d(\vv,\vs) \;\big|\; \vv,\vs\in V_h,\ \vv=\uD\text{ and }\vs=\rD\text{ on }\setNodeDir\big\}.
\end{align}
Each summand is independent of the orientation of $\edge$, since interchanging $\vec x$ and $\vec y$ flips the signs of $\vec i_\edge$, $\vec\gamma^\mathrm d_\edge$ and $\vec\kappa^\mathrm d_\edge$, while $\vec C_\bullet$ is even and $\psi_\edge$ is invariant. The discrete solution is unique as well. Although $\mathfrak E^\mathrm d$ is not the restriction of $\mathfrak E$ to $V_h$, it is positive definite on differences of admissible fields, so $\Pi^\mathrm d$ is strictly convex on the convex set of admissible fields in \cref{eq:discrete-min-problem}. To see this, let $\mathfrak E^\mathrm d(\vv,\vs)=0$ for such a difference $(\vv,\vs)$. Then $\vec\gamma^\mathrm d_\edge=\vec\kappa^\mathrm d_\edge=\vec 0$ on every edge by \cref{eq:aniso-bounds,eq:boundCnm}. Since $\vec\kappa^\mathrm d_\edge=\vec 0$, the field $\vs$ takes equal values at the endpoints of each edge and is thus constant on the connected graph $\graph$; as $\vs=\vec 0$ on $\setNodeDir$, it vanishes. With $\vs=\vec 0$, the condition $\vec\gamma^\mathrm d_\edge=\vec 0$ implies $\vv=\vec 0$ in the same way.

\section{Consistency analysis}\label{sec:formal-limit}

We show that the graph operators associated with the discrete problem \cref{eq:discrete-min-problem} are pointwise consistent with a heterogeneous, anisotropic local Cosserat model. Following the strategy for the graph Laplacian in~\cite{Hein2005,Hein2007}, we introduce nonlocal operators as an intermediate step and prove discrete-to-nonlocal and nonlocal-to-local consistency. 
In this section, we additionally assume $\psi(\cdot,\vec i)\in\mathcal C^2(\overline\Omega)$ with $\sup_{\vec i\in\mathbb S^2}\|\psi(\cdot,\vec i)\|_{\mathcal C^2(\overline\Omega)}<\infty$.

\subsection{Graph operators}\label{sec:operators}
We first rewrite the discrete problem \cref{eq:discrete-min-problem} in terms of graph operators. To compare it later with nonlocal and local continuum models, we need strains defined for discrete and continuous fields. For fields $\vu,\vr$ and distinct points $\vec x,\vec y\in\overline\Omega$, let $\vec i\coloneqq\vec i_{\vec x\vec y}$ and $\vec C_\bullet\coloneqq\vec C_\bullet(\vec i)$; we extend \cref{eq:edge-discrete-strains} to
\begin{align}
    \begin{split}
    \vec\gamma^\mathrm d(\vu,\vr)(\vec x,\vec y)&\coloneqq\frac{\vu(\vec y)-\vu(\vec x)}{|\vec y-\vec x|}+\vec i\times\frac{\vr(\vec x)+\vr(\vec y)}{2},\\
    \vec\kappa^\mathrm d(\vr)(\vec x,\vec y)&\coloneqq\frac{\vr(\vec y)-\vr(\vec x)}{|\vec y-\vec x|}.
    \end{split}\label{eq:discrete-strains}
\end{align}
We omit the fields in $\vec\gamma^\mathrm d$ and $\vec\kappa^\mathrm d$ when they are clear. In terms of~\cref{eq:discrete-strains}, the single-fiber energy per unit length in \cref{eq:discrete-energy} becomes the \emph{pair energy density}
\begin{align}\label{eq:energy-density}
    w^\mathrm d(\vu,\vr)(\vec x,\vec y)\coloneqq\frac12\Big[(\vec\gamma^\mathrm d)^\top\vec C_\mathrm u\vec\gamma^\mathrm d+(\vec\kappa^\mathrm d)^\top\vec C_\mathrm r\vec\kappa^\mathrm d\Big](\vec x,\vec y).
\end{align}
For a field $\vu$ that can be evaluated on $\setNode$, e.g., $\vu_h\in V_h$ or a continuous field on~$\overline\Omega$, we denote by $\nvu\coloneqq(\vu(\vec x))_{\vec x\in\setNode}\in(\R^3)^{\setNode}$ its \emph{nodal vector}. Since \cref{eq:discrete-strains,eq:energy-density} only use point values, they apply to nodal vectors. 

Let $\eta\colon[0,\infty)\to[0,\infty)$ be a bounded measurable kernel profile with $\supp\eta\subset[0,1]$, positive on a set of positive measure, and set
\begin{align}\label{eq:kernel}
\eta_\epsilon(t)\coloneqq\epsilon^{-3}\eta\Big(\frac t\epsilon\Big), \qquad c_\eta\coloneqq2\Big(\int_0^1\eta(t)t^3\,\mathrm dt\Big)^{-1}.
\end{align}
We combine $\eta_\epsilon$ with $\psi$ at the midpoint $\vec m_{\vec x\vec y}$ to form the \emph{anisotropic kernel}
\begin{align}\label{eq:aniso-kernel}
\eta_\epsilon^\psi(\vec x,\vec y)\coloneqq\eta_\epsilon(|\vec y-\vec x|)\,\psi(\vec m_{\vec x\vec y},\vec i_{\vec x\vec y}),\qquad\vec x\neq\vec y.
\end{align}
Since $\psi$ is even and evaluated at the midpoint, $\eta_\epsilon^\psi$ is symmetric, $\eta_\epsilon^\psi(\vec y,\vec x)=\eta_\epsilon^\psi(\vec x,\vec y)$. Evaluating $\psi$ at one endpoint instead would break this symmetry, and with it the self-adjointness of the graph operators and the divergence structure of the continuum limit; see \cref{eq:S-rho-expansion}.

We define the elastic \emph{graph energy}
\begin{align}\label{eq:graph-energy}
    \mathfrak E_{k,\epsilon}(\nvu,\nvr)
    \coloneqq\frac{c_\eta}{2k(k-1)\epsilon}\sum_{\vec x\in\setNode}\sum_{\vec y\in\setNode\setminus\{\vec x\}}\eta_\epsilon^\psi(\vec x,\vec y)\,|\vec y-\vec x|\,w^\mathrm d(\nvu,\nvr)(\vec x,\vec y).
\end{align}
Since $\supp\eta\subset[0,1]$, only adjacent pairs contribute to \cref{eq:graph-energy}, and each edge is counted twice. For $\eta=\mathds 1_{[0,1]}$, we have $c_\eta=8$, and since both orientations of an edge carry the same weight $\psi_\edge$, the graph energy is the rescaled energy \cref{eq:discrete-energy},
\begin{equation}\label{eq:energy-scaling}
    \mathfrak E_{k,\epsilon}(\nvu_h,\nvr_h)
    =\frac{c_\eta}{k(k-1)\epsilon^4}\,\mathfrak E^\mathrm d(\vu_h,\vr_h)
    \qquad\text{for }\vu_h,\vr_h\in V_h.
\end{equation}
General profiles $\eta$ additionally weight the edge contributions by distance or, in expectation, model soft random geometric graphs~\cite{Penrose2016}, whose connection probabilities depend on the node separation.

By symmetry of $\eta_\epsilon^\psi$ and $w^\mathrm d$, the first variation of $\mathfrak E_{k,\epsilon}$ is, for all $\nvv,\nvs\in(\R^3)^{\setNode}$,
\begin{align}\label{eq:graph-variation}
    \langle\delta\mathfrak E_{k,\epsilon}(\nvu,\nvr),(\nvv,\nvs)\rangle
    =-\frac1k\sum_{\vec x\in\setNode}\Big[\mathcal L^\mathrm u_{k,\epsilon}(\nvu,\nvr)\cdot\nvv+\mathcal L^\mathrm r_{k,\epsilon}(\nvu,\nvr)\cdot\nvs\Big](\vec x)
\end{align}
with the \emph{graph operators}, i.e., the resultant internal forces and moments at $\vec x$,
\begin{equation}\label{eq:graph-ops}
\begin{aligned}
    \mathcal L^\mathrm u_{k,\epsilon}(\nvu,\nvr)(\vec x)
    &\coloneqq\frac{c_\eta}{(k-1)\epsilon}\sum_{\vec y\in\setNode\setminus\{\vec x\}}\big[\eta_\epsilon^\psi\,\vec C_\mathrm u\vec\gamma^\mathrm d\big](\vec x,\vec y),\\
    \mathcal L^\mathrm r_{k,\epsilon}(\nvu,\nvr)(\vec x)
    &\coloneqq\frac{c_\eta}{(k-1)\epsilon}\sum_{\vec y\in\setNode\setminus\{\vec x\}}\Big[\eta_\epsilon^\psi\Big(\vec C_\mathrm r\vec\kappa^\mathrm d+\frac12(\vec y-\vec x)\times\vec C_\mathrm u\vec\gamma^\mathrm d\Big)\Big](\vec x,\vec y).
\end{aligned}
\end{equation}
By \cref{eq:graph-variation}, for $\eta=\mathds 1_{[0,1]}$ the Euler--Lagrange equations of \cref{eq:discrete-min-problem} are the following nodal balances, which we also use for general $\eta$:
\begin{align}\label{eq:discrete-problem}
    \mathcal L^\bullet_{k,\epsilon}(\nvu_h,\nvr_h)(\vec x)=-\frac{c_\eta}{(k-1)\epsilon^4}\int_\Sigma\psi\,\vf_\bullet\,\varphi_{\vec x}\,\mathrm ds,
    \qquad\vec x \in\setNode\setminus\setNodeDir,\ \bullet\in\{\mathrm u,\mathrm r\}.
\end{align}

\subsection{Discrete-to-nonlocal consistency}\label{sec:discrete-to-nonlocal}
Next, we introduce nonlocal operators and show that the graph operators are close to them with high probability. Replacing the averages over $\vec y\in\setNode\setminus\{\vec x\}$ and $\vec x\in\setNode$ in \cref{eq:graph-energy} by expectations with respect to $\rho$, we define, for $\vu,\vr\in \mathcal C^0(\overline\Omega;\R^3)$, the elastic \emph{nonlocal energy}
\begin{align}\label{eq:nonlocal-energy-def}
    \mathfrak E_\epsilon(\vu,\vr)
    \coloneqq\frac{c_\eta}{2\epsilon}\int_\Omega\int_\Omega\eta_\epsilon^\psi(\vec x,\vec y)\,|\vec y-\vec x|\,w^\mathrm d(\vu,\vr)(\vec x,\vec y)\,\rho(\vec x)\rho(\vec y)\,\mathrm d\vec y\,\mathrm d\vec x.
\end{align}
By symmetry of $\eta_\epsilon^\psi$, the first variation of the nonlocal energy is, for $\vv,\vs\in \mathcal C^0(\overline\Omega;\R^3)$,
\begin{align}\label{eq:nonlocal-variation}
    \langle\delta\mathfrak E_\epsilon(\vu,\vr),(\vv,\vs)\rangle
    =-\int_\Omega\rho\,\Big[\mathcal L^\mathrm u_\epsilon(\vu,\vr)\cdot\vv+\mathcal L^\mathrm r_\epsilon(\vu,\vr)\cdot\vs\Big]\,\mathrm d\vec x
\end{align}
with the \emph{nonlocal operators}, i.e., the nonlocal counterparts of \cref{eq:graph-ops},
\begin{equation}\label{eq:nonlocal-ops}
\begin{aligned}
    \mathcal L^\mathrm u_\epsilon(\vu,\vr)(\vec x)
    &\coloneqq\frac{c_\eta}{\epsilon}\int_\Omega\big[\eta_\epsilon^\psi\,\vec C_\mathrm u\vec\gamma^\mathrm d\big](\vec x,\vec y)\,\rho(\vec y)\,\mathrm d\vec y,\\
    \mathcal L^\mathrm r_\epsilon(\vu,\vr)(\vec x)
    &\coloneqq\frac{c_\eta}{\epsilon}\int_\Omega\Big[\eta_\epsilon^\psi\Big(\vec C_\mathrm r\vec\kappa^\mathrm d+\frac12(\vec y-\vec x)\times\vec C_\mathrm u\vec\gamma^\mathrm d\Big)\Big](\vec x,\vec y)\,\rho(\vec y)\,\mathrm d\vec y.
\end{aligned}
\end{equation}

The graph operators are Monte Carlo approximations of the nonlocal operators. To quantify the deviation,
we use Bernstein's inequality~\cite{Dubhashi2009}: if $Y_1,\ldots,Y_n$ are i.i.d.\ real random variables with $\mathbb E[Y_j]=\mu$, $\operatorname{Var}(Y_j)\leq\sigma^2$ and $|Y_j-\mu|\leq b$ almost surely, then for all $t>0$,
\begin{equation}\label{eq:bernstein}
    \mathbb P\bigg(\Big|\frac1n\sum_{j=1}^nY_j-\mu\Big|\geq t\bigg)
    \leq2\exp\bigg(-\frac{nt^2}{2(\sigma^2+bt/3)}\bigg).
\end{equation}

For $0<\epsilon\le1$, $M>0$ and a measurable $a\colon\Omega\times\Omega\to\R$ with $|a(\vec x,\vec y)|\le M\epsilon^{-3}\mathds 1_{[0,\epsilon]}(|\vec y-\vec x|)$, let
\[
    A(\vec x)\coloneqq\frac1{k-1}\sum_{\vec y\in\setNode\setminus\{\vec x\}}a(\vec x,\vec y),
    \qquad
    \bar A(\vec x)\coloneqq\int_\Omega a(\vec x,\vec y)\rho(\vec y)\,\mathrm d\vec y.
\]

\begin{lemma}[Concentration]\label{lem:concentration}
There is a constant $c>0$ depending only on $\rho_\mathrm{max}$ such that for all such $a$, $k\ge2$ and $t>0$,
\[
    \mathbb P\Big(\max_{\vec x\in\setNode}|A(\vec x)-\bar A(\vec x)|\ge t\Big)
    \le2k\exp\Big(-\frac{ck\epsilon^3t^2}{M^2+Mt}\Big).
\]
\end{lemma}

\begin{proof}
The proof follows that of~\cite[Lem.~3.6]{BungertMartinet25}. Conditionally on a node $\vec x$, the other $k-1$ nodes are i.i.d.\ with density $\rho$, so $A(\vec x)$ is an average of $k-1$ i.i.d.\ random variables with mean $\bar A(\vec x)$. They deviate from it by at most $b\coloneqq2M\epsilon^{-3}$ and have variance at most $\sigma^2\coloneqq\frac{4\pi}3\rho_\mathrm{max}M^2\epsilon^{-3}$. Hence \cref{eq:bernstein} with $k-1\ge k/2$ and a union bound over the $k$ nodes give the claim.
\end{proof}

For Lipschitz fields $\vu,\vr\colon\overline\Omega\to\R^3$ with constants $\operatorname{Lip}(\vu)$ and $\operatorname{Lip}(\vr)$, let
\begin{equation*}
    \|(\vu,\vr)\|_{\mathrm{Lip}}\coloneqq\operatorname{Lip}(\vu)+\operatorname{Lip}(\vr)+\|\vr\|_{L^\infty(\Omega)}.
\end{equation*}

\begin{lemma}[Discrete-to-nonlocal consistency]\label{lem:discrete-to-nonlocal}
There is a constant $C>0$ depending only on $\eta$, $\rho_\mathrm{max}$, $\psi_\mathrm{max}$, $\vec C_\mathrm u$ and $\vec C_\mathrm r$ such that for all Lipschitz fields $\vu,\vr\colon\overline\Omega\to\R^3$, $0<\epsilon\leq1$, $0<\lambda\leq\epsilon^{-1}$ and $k\geq2$, the event
\begin{equation*}
    \max_{\vec x\in\setNode}\sum_{\bullet\in\{\mathrm u,\mathrm r\}}\big|\mathcal L^\bullet_{k,\epsilon}(\nvu,\nvr)(\vec x)-\mathcal L^\bullet_\epsilon(\vu,\vr)(\vec x)\big|\leq\|(\vu,\vr)\|_{\mathrm{Lip}}\,\lambda
\end{equation*}
has probability at least $1-12\exp\big(-Ck\epsilon^5\lambda^2+\log k\big)$.
\end{lemma}

\begin{proof}
Let $K\coloneqq\|(\vu,\vr)\|_{\mathrm{Lip}}$. Each of the six components of $\mathcal L^\mathrm u_{k,\epsilon}(\nvu,\nvr)(\vec x)$ and $\mathcal L^\mathrm r_{k,\epsilon}(\nvu,\nvr)(\vec x)$ is of the form $A(\vec x)$, with $\bar A(\vec x)$ the corresponding component of the nonlocal operator. Since $|\vec\gamma^\mathrm d|\le K$, $|\vec\kappa^\mathrm d|\le K$ and $\eta_\epsilon^\psi(\vec x,\vec y)\le C\epsilon^{-3}\mathds 1_{[0,\epsilon]}(|\vec y-\vec x|)$ by \cref{eq:aniso-bounds}, \cref{lem:concentration} applies with $M=CK\epsilon^{-1}$. We take $t=K\lambda/6$. Since $\epsilon\lambda\le1$, we have $M^2+Mt\le CK^2\epsilon^{-2}$, so the exponent is at least $Ck\epsilon^5\lambda^2$. A union bound over the six components gives the claim.
\end{proof}

\subsection{Local operators}\label{sec:local-ops}
We now define the local operators, which the nonlocal operators approximate as $\epsilon\to0$ (\cref{sec:nonlocal-to-local}). 
For a matrix field $\vec A$, $(\operatorname{div}\vec A)_a\coloneqq\partial_1A_{a1}+\partial_2A_{a2}+\partial_3A_{a3}$ denotes the row-wise divergence, and $\operatorname{sym}\vec A\coloneqq\frac12(\vec A+\vec A^\top)$ and $\operatorname{skew}\vec A\coloneqq\frac12(\vec A-\vec A^\top)$ denote its symmetric and skew-symmetric parts. For a vector field $\vu$, we use $(\nabla\vu)_{ab}\coloneqq\partial_bu_a$, so that $\nabla\vu\,\vec i$ is the derivative of $\vu$ in direction $\vec i$, and $\operatorname{curl}\vu\coloneqq\nabla\times\vu$. For $\vec w\in\R^3$, $[\vec w]_\times$ denotes the skew-symmetric matrix with $[\vec w]_\times\vec v=\vec w\times\vec v$, and for $\vec A\in\R^{3\times3}$, $\vec A^\vee\coloneqq\frac12(A_{32}-A_{23},\,A_{13}-A_{31},\,A_{21}-A_{12})^\top$, so that $([\vec w]_\times)^\vee=\vec w$.
We use the identities
\begin{equation}\label{eq:skew-ids}
    \operatorname{skew}\nabla\vu=\big[\tfrac12\operatorname{curl}\vu\big]_\times,
    \qquad
    \vec i\times\vec w=2\big(\operatorname{skew}(\vec w\otimes\vec i)\big)^\vee.
\end{equation}
We write $i_a$ for the components of $\vec i\in\mathbb S^2$ and $\delta_{ab}$ for the Kronecker delta. The odd moments of the surface measure on $\mathbb S^2$ vanish, and the second and fourth are
\begin{equation}\label{eq:sphere-moments}
    \int_{\mathbb S^2}i_ai_b\,\mathrm d\vec i=\frac{4\pi}{3}\delta_{ab},
    \qquad
    \int_{\mathbb S^2}i_ai_bi_ci_d\,\mathrm d\vec i=\frac{4\pi}{15}\big(\delta_{ab}\delta_{cd}+\delta_{ac}\delta_{bd}+\delta_{ad}\delta_{bc}\big).
\end{equation}
For smooth fields $\vu,\vr\colon\Omega\to\R^3$, $\vec x\in\Omega$ and $\vec i\in\mathbb S^2$, the directional strains
\begin{align}\label{eq:strains}
    \vec\gamma(\vec x,\vec i)\coloneqq\nabla\vu(\vec x)\vec i+\vec i\times\vr(\vec x)=\big(\nabla\vu-[\vr]_\times\big)(\vec x)\,\vec i,
    \qquad
    \vec\kappa(\vec x,\vec i)\coloneqq\nabla\vr(\vec x)\vec i
\end{align}
coincide with the edge strains \cref{eq:edge-strains} for $\vec i=\vec i_\edge$ and are linear, hence odd, in $\vec i$.
Averaging the beam constitutive laws over all directions against the orientation weight $\psi$ yields the effective force and moment stresses
\begin{equation}\label{eq:eff-stresses}
\begin{aligned}
    \vec N(\vu,\vr)(\vec x)&\coloneqq\int_{\mathbb S^2}\big[\psi\,\vec C_\mathrm u\vec\gamma\otimes\vec i\big](\vec x,\vec i)\,\mathrm d\vec i,\\
    \vec M(\vr)(\vec x)&\coloneqq\int_{\mathbb S^2}\big[\psi\,\vec C_\mathrm r\vec\kappa\otimes\vec i\big](\vec x,\vec i)\,\mathrm d\vec i,
\end{aligned}
\end{equation}
and we define the \emph{local operators}
\begin{equation}\label{eq:local-ops}
\begin{aligned}
    \mathcal L^\mathrm u(\vu,\vr)&\coloneqq\frac1\rho\operatorname{div}\big(\rho^2\vec N(\vu,\vr)\big),\\
    \mathcal L^\mathrm r(\vu,\vr)&\coloneqq\frac1\rho\operatorname{div}\big(\rho^2\vec M(\vr)\big)+\rho\int_{\mathbb S^2}\big[\psi\,\vec i\times\vec C_\mathrm u\vec\gamma\big](\cdot,\vec i)\,\mathrm d\vec i\\ &\;=\frac1\rho\operatorname{div}\big(\rho^2\vec M(\vr)\big)+2\rho\big(\operatorname{skew}\vec N(\vu,\vr)\big)^\vee,
\end{aligned}
\end{equation}
where the last equality follows from \cref{eq:skew-ids}. The system $\mathcal L^\mathrm u(\vu,\vr)=\mathcal L^\mathrm r(\vu,\vr)=\vec 0$ is a heterogeneous, anisotropic linear Cosserat (micropolar) equilibrium system with microrotation $\vr$ and stiffness weighted by $\rho^2$ and $\psi$, in which the skew part of the force stress acts as a volume couple in the balance of moments.

With the local energy density $w(\vu,\vr)\coloneqq\frac12\big(\vec\gamma^\top\vec C_\mathrm u\vec\gamma+\vec\kappa^\top\vec C_\mathrm r\vec\kappa\big)$, the local operators are the first variation of the local energy
\begin{equation}\label{eq:local-energy-def}
    \mathfrak E_0(\vu,\vr)
    \coloneqq\int_\Omega\rho(\vec x)^2\int_{\mathbb S^2}\big[\psi\,w(\vu,\vr)\big](\vec x,\vec i)\,\mathrm d\vec i\,\mathrm d\vec x
\end{equation}
in the sense of \cref{eq:nonlocal-variation}: for compactly supported $\vv,\vs$,
\begin{equation*}
    \langle\delta\mathfrak E_0(\vu,\vr),(\vv,\vs)\rangle=-\int_\Omega\rho\,\big[\mathcal L^\mathrm u(\vu,\vr)\cdot\vv+\mathcal L^\mathrm r(\vu,\vr)\cdot\vs\big]\,\mathrm d\vec x.
\end{equation*}

\begin{example}[Anisotropic coupling and isotropic reduction]\label{ex:fabric}
For the fiber laws \cref{eq:fiber-laws}, let $\vec G\coloneqq\nabla\vu-[\vr]_\times$, so that $\vec\gamma=\vec G\vec i$, and let $\vec F^{(2)}(\vec x)\coloneqq\int_{\mathbb S^2}\psi(\vec x,\vec i)\,\vec i\otimes\vec i\,\mathrm d\vec i$ be the \emph{fabric tensor}. Its eigenvectors are the principal fiber directions, and $\vec F^{(2)}=\frac{4\pi}{3}\vec I$ for $\psi\equiv1$. Since $\vec C_\mathrm u(\vec i)\vec G\vec i=c_\mathrm s\vec G\vec i+(c_\mathrm a-c_\mathrm s)(\vec i^\top\vec G\vec i)\,\vec i$, the force stress \cref{eq:eff-stresses} is
\[
    \vec N(\vu,\vr)=c_\mathrm s\,\vec G\,\vec F^{(2)}+(c_\mathrm a-c_\mathrm s)\int_{\mathbb S^2}\psi\,(\vec i^\top\vec G\vec i)\,\vec i\otimes\vec i\,\mathrm d\vec i .
\]
The second term is symmetric, so $\operatorname{skew}\vec N=c_\mathrm s\operatorname{skew}(\vec G\vec F^{(2)})$. Its part from the symmetric strain, $c_\mathrm s\operatorname{skew}(\operatorname{sym}\nabla\vu\,\vec F^{(2)})=\frac12c_\mathrm s(\operatorname{sym}\nabla\vu\,\vec F^{(2)}-\vec F^{(2)}\operatorname{sym}\nabla\vu)$, vanishes for all strains only if $\vec F^{(2)}$ is a multiple of $\vec I$. For instance, if $\vec F^{(2)}=\operatorname{diag}(f_1,f_2,f_3)$ and $\operatorname{sym}\nabla\vu=s\,(\vec e_1\otimes\vec e_2+\vec e_2\otimes\vec e_1)$ is a shear in the $(x_1,x_2)$-plane, this part contributes the couple $c_\mathrm s\rho\,s\,(f_1-f_2)\,\vec e_3$ to the moment balance: unequal fiber alignment turns shear into rotation.

In the isotropic case $\psi\equiv 1$, \cref{eq:sphere-moments} reduces the effective stresses to the isotropic Cosserat relations
\begin{equation}\label{eq:eff-fiber}
\begin{aligned}
    \vec N&=\mu_1(\operatorname{div}\vu)\vec I+2\mu_2\operatorname{sym}\nabla\vu+2\mu_3\big(\operatorname{skew}\nabla\vu-[\vr]_\times\big),\\
    \vec M&=\beta_1(\operatorname{div}\vr)\vec I+\beta_2(\nabla\vr)^\top+\beta_3\nabla\vr,
\end{aligned}
\end{equation}
with the moduli
\begin{align*}
    \mu_1&=\tfrac{4\pi}{15}(c_\mathrm a-c_\mathrm s),&
    \mu_2&=\tfrac{2\pi}{15}(2c_\mathrm a+3c_\mathrm s),&
    \mu_3&=\tfrac{2\pi}{3}c_\mathrm s,\\
    \beta_1&=\tfrac{4\pi}{15}(c_\mathrm t-c_\mathrm b),&
    \beta_2&=\tfrac{4\pi}{15}(c_\mathrm t-c_\mathrm b),&
    \beta_3&=\tfrac{4\pi}{15}(c_\mathrm t+4c_\mathrm b),
\end{align*}
and, by \cref{eq:skew-ids}, the coupling term simplifies to $2\rho(\operatorname{skew}\vec N)^\vee=2\mu_3\rho\,(\operatorname{curl}\vu-2\vr)$.
\end{example}

\subsection{Nonlocal-to-local consistency}\label{sec:nonlocal-to-local}
Let $\Omega_\epsilon\coloneqq\{\vec x\in\Omega\with \operatorname{dist}(\vec x,\partial\Omega)>\epsilon\}$.
For a bounded kernel profile $\chi\colon[0,\infty)\to[0,\infty)$ with $\supp\chi\subset[0,1]$, let $\alpha_\chi\coloneqq\frac12c_\eta\int_0^1\chi(t)t^3\,\mathrm dt$, so that $\alpha_\eta=1$ by \cref{eq:kernel}. In polar coordinates, for every bounded measurable $g\colon\mathbb S^2\to\R$,
\begin{equation}\label{eq:polar}
    \frac{c_\eta}2\int_{B_1(\vec 0)}\chi(|\vec z|)\,|\vec z|\,
    g\Big(\frac{\vec z}{|\vec z|}\Big)\,\mathrm d\vec z
    =\alpha_\chi\int_{\mathbb S^2}g(\vec i)\,\mathrm d\vec i.
\end{equation}
As in~\cite{Hein2005,Hein2007} for the graph Laplacian, the proof expands the integrands along rays, cancels the odd terms by symmetry, and writes the even terms as integrals over $\mathbb S^2$.

\begin{lemma}[Nonlocal-to-local consistency]\label{lem:nonlocal-to-local}
There is a constant $C>0$ depending only on $\eta$, $\rho$, $\psi$, $\vec C_\mathrm u$ and $\vec C_\mathrm r$ such that for all $\vu,\vr\in \mathcal C^3(\overline\Omega;\R^3)$ and $0<\epsilon\leq1$,
\begin{equation*}
    \sup_{\vec x\in\Omega_\epsilon}\sum_{\bullet\in\{\mathrm u,\mathrm r\}}\big|\mathcal L^\bullet_\epsilon(\vu,\vr)(\vec x)-\mathcal L^\bullet(\vu,\vr)(\vec x)\big|\leq C\big(\|\vu\|_{\mathcal C^3(\overline\Omega)}+\|\vr\|_{\mathcal C^3(\overline\Omega)}\big)\,\epsilon.
\end{equation*}
\end{lemma}

\begin{proof}
\resetproofsteps
Fix $\vec x\in\Omega_\epsilon$, so that $B_\epsilon(\vec x)\subset\Omega$. Throughout, $\mathcal O(\cdot)$ hides constants depending only on $\eta$, $\rho$, $\psi$, $\vec C_\mathrm u$ and $\vec C_\mathrm r$, times $\|\vu\|_{\mathcal C^3(\overline\Omega)}+\|\vr\|_{\mathcal C^3(\overline\Omega)}$.

\proofstep{Expansion along a ray}\label{step:ray}
Let $\vec y=\vec x+h\vec i$ with $0<h\leq\epsilon$ and $\vec i\in\mathbb S^2$, and let $\partial_{\vec i}$ denote the spatial derivative in direction $\vec i$. Taylor expansion around $\vec x$ gives $\vu(\vec y)=\vu+h\,\partial_{\vec i}\vu+\frac12h^2\,\partial_{\vec i}^2\vu+\mathcal O(h^3)$, and likewise for $\vr$, with all fields on the right-hand side evaluated at $\vec x$. Inserting this into \cref{eq:discrete-strains} gives
\begin{equation}\label{eq:ST-expansion}
\vec\gamma^\mathrm d(\vec x,\vec y)=\vec\gamma(\vec x,\vec i)+\frac h2\,\partial_{\vec i}\vec\gamma(\vec x,\vec i)+\mathcal O(h^2),
\end{equation}
where $\partial_{\vec i}$ acts on the first argument, and the same expansion holds for $(\vec\kappa^\mathrm d,\vec\kappa)$. Expanding $\rho(\vec y)=\rho+h\,\partial_{\vec i}\rho+\mathcal O(h^2)$ 
and the midpoint weight $\psi(\vec x+\frac12h\vec i,\vec i)=\psi(\vec x,\vec i)+\frac12h\,\partial_{\vec i}\psi(\vec x,\vec i)+\mathcal O(h^2)$, and multiplying
by \cref{eq:ST-expansion} yields the midpoint identity
\begin{equation}\label{eq:S-rho-expansion}
    \psi\Big(\vec x+\frac h2\vec i,\vec i\Big)\,\vec\gamma^\mathrm d(\vec x,\vec y)\rho(\vec y)
    =\Big[\rho\,\psi\vec\gamma+\frac{h}{2\rho}\,\partial_{\vec i}\big(\rho^2\psi\vec\gamma\big)\Big](\vec x,\vec i)
    +\mathcal O(h^2),
\end{equation}
and likewise for $(\vec\kappa^\mathrm d,\vec\kappa)$.

\proofstep{Force operator}\label{step:parity}
We substitute $\vec y=\vec x+\epsilon\vec z$ with $\vec z\in B_1(\vec 0)$ in \cref{eq:nonlocal-ops}, so that $h=\epsilon|\vec z|$ and $\vec i=\vec z/|\vec z|$, and insert \cref{eq:S-rho-expansion}. The leading term vanishes, since $\eta(|\vec z|)$, $\psi(\vec x,\vec i)$ and $\vec C_\mathrm u(\vec i)$ are even and $\vec\gamma(\vec x,\vec i)$ is odd under $\vec z\mapsto-\vec z$, and the remainder is $\mathcal O(\epsilon)$. In the middle term, \cref{eq:polar} with $\chi=\eta$ reduces the integral over $B_1(\vec 0)$ to one over $\mathbb S^2$:
\begin{align*}
    \mathcal L^\mathrm u_\epsilon(\vu,\vr)(\vec x)
    =\frac1\rho\int_{\mathbb S^2}\vec C_\mathrm u(\vec i)\,\partial_{\vec i}\big(\rho^2\psi\vec\gamma\big)(\vec x,\vec i)\,\mathrm d\vec i+\mathcal O(\epsilon),\end{align*}
which equals $\mathcal L^\mathrm u(\vu,\vr)(\vec x)+\mathcal O(\epsilon)$, since $\partial_{\vec i}=\sum_{a=1}^3i_a\partial_a$ and $\vec C_\mathrm u(\vec i)$ is constant in~$\vec x$.

\proofstep{Moment operator}\label{step:moment}
The curvature part of \cref{eq:nonlocal-ops} is treated as in \cref{step:parity}, with $(\vec\gamma^\mathrm d,\vec\gamma,\vec C_\mathrm u)$ replaced by $(\vec\kappa^\mathrm d,\vec\kappa,\vec C_\mathrm r)$, and yields $\rho^{-1}\operatorname{div}(\rho^2\vec M(\vr))+\mathcal O(\epsilon)$. In the coupling part, $\frac12(\vec y-\vec x)=\frac12\epsilon|\vec z|\vec i$ compensates $\epsilon^{-1}$, 
so only the leading term of \cref{eq:S-rho-expansion} remains, which \cref{eq:polar} turns into $\rho\int_{\mathbb S^2}[\psi\,\vec i\times\vec C_\mathrm u\vec\gamma](\vec x,\vec i)\,\mathrm d\vec i+\mathcal O(\epsilon)$ as in \cref{step:parity}.
All constants are uniform in $\vec x\in\Omega_\epsilon$, which concludes the proof.
\end{proof}

\begin{remark}[Regularity and higher order]\label{rem:higher-order}
The proof only uses that the second derivatives of $\vu$ and $\vr$ are Lipschitz continuous, so \cref{lem:nonlocal-to-local} also holds for $\vu,\vr\in\mathcal C^{2,1}(\overline\Omega;\R^3)$, with the corresponding norms. If $\vu,\vr\in \mathcal C^4(\overline\Omega;\R^3)$, $\rho\in \mathcal C^3(\overline\Omega)$, and $\psi(\cdot,\vec i)\in \mathcal C^3(\overline\Omega)$ uniformly in $\vec i$, then the $\mathcal O(h^2)$ terms in \cref{eq:S-rho-expansion} are odd in $\vec i$ and cancel by symmetry as well, which improves the rate to $\mathcal O(\epsilon^2)$.
\end{remark}

\subsection{Pointwise consistency}\label{sec:pointwise}
Combining \cref{lem:discrete-to-nonlocal,lem:nonlocal-to-local} with $\|(\vu,\vr)\|_{\mathrm{Lip}}\leq C_\Omega\big(\|\vu\|_{\mathcal C^3(\overline\Omega)}+\|\vr\|_{\mathcal C^3(\overline\Omega)}\big)$, where $C_\Omega$ depends only on $\Omega$, yields the following result.

\begin{corollary}[Pointwise consistency]\label{cor:pointwise-consistency}
There are constants $C_1,C_2>0$ depending only on $\Omega$, $\eta$, $\rho$, $\psi$, $\vec C_\mathrm u$ and $\vec C_\mathrm r$ such that for all $\vu,\vr\in \mathcal C^3(\overline\Omega;\R^3)$, $0<\epsilon\leq1$, $0<\lambda\leq\epsilon^{-1}$ and $k\geq2$, the event
\begin{equation*}
    \max_{\vec x\in\setNode\cap\Omega_\epsilon}\sum_{\bullet\in\{\mathrm u,\mathrm r\}}\big|\mathcal L^\bullet_{k,\epsilon}(\nvu,\nvr)(\vec x)-\mathcal L^\bullet(\vu,\vr)(\vec x)\big|\leq C_1\big(\|\vu\|_{\mathcal C^3(\overline\Omega)}+\|\vr\|_{\mathcal C^3(\overline\Omega)}\big)(\lambda+\epsilon)
\end{equation*}
has probability at least $1-12\exp\big(-C_2k\epsilon^5\lambda^2+\log k\big)$.
\end{corollary}

\begin{remark}[Scaling] \label{rem:scaling}
The choice $\lambda=\epsilon$ balances both errors and gives a consistency error of order $\epsilon$ with probability close to one provided $\epsilon\gg(\log k/k)^{1/7}$. Consistency without rate holds for $\epsilon\gg(\log k/k)^{1/5}$; for the scalar graph Laplacian in dimension $d$, the same argument gives the exponents $1/(d+4)$ and $1/(d+2)$, and the latter is the scaling condition for pointwise consistency in~\cite{Hein2007}.
\end{remark}

\section{\texorpdfstring{$\Gamma$}{Gamma}-convergence and convergence of the discrete solutions}
\label{sec:gamma}

\Cref{sec:formal-limit} identifies the anisotropic Cosserat energy $\mathfrak E_0$ in~\cref{eq:local-energy-def} as the limit of the graph energies, but only through operators acting on smooth fields. Consistency implies convergence of the discrete solutions only together with a stability estimate. For the scalar graph Laplacian, the maximum principle provides one. The coupled, vector-valued graph operators have no comparison principle. 
We therefore follow the variational route of~\cref{fig:continuum-limit}: we show $\Gamma$-convergence of the energies, which together with compactness yields convergence of the discrete solutions~\cite{Braides2002}. This route needs neither a smooth limit solution nor the consistency regime $\epsilon\gg(\log k/k)^{1/5}$ of \cref{rem:scaling}, and it works down to the connectivity threshold $\epsilon\gg(\log k/k)^{1/3}$. Its compactness argument also yields a discrete Poincar\'e inequality, which replaces the maximum principle and, together with consistency, gives a convergence rate.

We consider problem \cref{eq:discrete-min-problem}, i.e., $\eta=\mathds 1_{[0,1]}$, so \cref{eq:energy-scaling} holds with $\epsilon=\epsilon_k$.

\subsection{Setting and results from the literature}\label{sec:setting}

Throughout this section, the connectivity radius is a sequence $\epsilon_k>0$, and $\graph$ and all derived quantities are those for $k$ nodes and radius $\epsilon_k$. Almost surely, the nodes are pairwise distinct. Let $\nu\coloneqq\rho\,\mathrm d\vec x$ be the sampling measure and $\nu_k\coloneqq\frac1k\sum_{\vec x\in\setNode}\delta_{\vec x}$ the empirical measure of the nodes. We compare nodal vectors on $\setNode$ with fields on $\Omega$ by transport maps.

\emph{Transport maps.} For a measurable map $T\colon\Omega\to\setNode$, the push-forward of $\nu$ under $T$ is the measure $T_\#\nu$ defined by $(T_\#\nu)(A)\coloneqq\nu(T^{-1}(A))$ for Borel sets $A\subset\R^3$. 
We say that $T$ transports $\nu$ to $\nu_k$ if $T_\#\nu=\nu_k$.
Such a map distributes the mass of $\nu$ equally among the nodes: the points sent to any one node have mass $1/k$.

\begin{proposition}[{\cite[Thm.~2.5]{GarcaTrillos2015}; see also~\cite{GarciaTrillos2015rate}}]\label{prop:transport}
Let $\Omega$, $\rho$, and $\vec X_1,\vec X_2,\ldots$ be as in \cref{sec:geometry}. With probability one, there are a constant $C>0$ and maps $T_k\colon\Omega\to\setNode$ with $(T_k)_\#\nu=\nu_k$ such that, for all sufficiently large $k$,
\begin{equation}\label{eq:transport-rate}
    \theta_k\coloneqq\|T_k-\mathrm{Id}\|_{L^\infty(\Omega)}
    \le C\Big(\frac{\log k}{k}\Big)^{1/3}.
\end{equation}
\end{proposition}
Redefining $T_k$ on a $\nu$-null set, we may assume that $|T_k\vec x-\vec x|\le\theta_k$ for all $\vec x\in\Omega$.
For $\vec x\in\setNode$, let $U_{\vec x}\coloneqq T_k^{-1}(\vec x)$ be the cell of $\vec x$. The cells partition $\Omega$, and each has mass $\nu(U_{\vec x})=1/k$ since the nodes are distinct. Since $(T_k)_\#\nu=\nu_k$, for all functions $g$ on $\setNode$ and $G$ on $\setNode\times\setNode$,
\begin{equation}\label{eq:pushforward}
    \begin{aligned}
        \frac1k\sum_{\vec x\in\setNode}g(\vec x)
        &=\int_\Omega g(T_k\vec x)\,\mathrm d\nu(\vec x),\\
        \frac1{k^2}\sum_{\vec x,\vec y\in\setNode}G(\vec x,\vec y)
        &=\int_\Omega\int_\Omega G(T_k\vec x,T_k\vec y)\,\mathrm d\nu(\vec y)\,\mathrm d\nu(\vec x).
    \end{aligned}
\end{equation}

For a nodal vector $\nvu\in(\R^3)^{\setNode}$, we call $\tilde{\vu}\coloneqq\nvu\circ T_k$ its lift. It is the piecewise constant field with value $\nvu(\vec x)$ on $U_{\vec x}$, and by~\cref{eq:pushforward}, $\|\tilde{\vu}\|_{L^2(\nu)}=\|\nvu\|_{L^2(\nu_k)}$, where $\|\nvu\|_{L^2(\nu_k)}^2 \coloneqq\frac1k\sum_{\vec x\in\setNode}|\nvu(\vec x)|^2$.

\emph{Convergence in $TL^2$.} Following~\cite{GarcaTrillos2015}, let $TL^2(\Omega;\R^3)$ be the set of pairs $(\nu',\vec f)$ of a probability measure $\nu'$ on $\Omega$ and $\vec f\in L^2(\nu';\R^3)$, with the metric
\[
    d_{TL^2}\big((\nu',\vec f),(\nu'',\vec g)\big)^2
    \coloneqq\inf_\pi\int_{\Omega\times\Omega}|\vec x-\vec y|^2
    +|\vec f(\vec x)-\vec g(\vec y)|^2\,\mathrm d\pi(\vec x,\vec y),
\]
where the infimum is taken over all couplings $\pi$ of $\nu'$ and $\nu''$, i.e., probability measures on $\Omega\times\Omega$ with $\pi(A\times\Omega)=\nu'(A)$ and $\pi(\Omega\times A)=\nu''(A)$ for all Borel sets $A\subset\Omega$. The metric penalizes both how far mass is moved and how much the values change. We use $TL^2$ only through the following characterization.

\begin{proposition}[{\cite[Sec.~3]{GarcaTrillos2015}}]\label{prop:TL2}
Let $T_k$ be as in \cref{prop:transport} with $\theta_k\to0$. Then $(\nu_k,\nvu_k)\to(\nu,\vu)$ in $TL^2$ if and only if $\tilde{\vu}_k\to\vu$ in $L^2(\Omega;\R^3)$.
\end{proposition}

Moreover, $(\nu_k,\nvu_k,\nvr_k)\to(\nu,\vu,\vr)$ in $TL^2$ means that both components converge. In particular, the norms $\|\nvu_k\|_{L^2(\nu_k)}$ converge along $TL^2$-convergent sequences.

\emph{Scaling.} We assume the scaling
\begin{equation}\label{eq:scaling}
    \epsilon_k\to0,\qquad\Big(\frac{\log k}{k}\Big)^{1/3}\ll\epsilon_k
    \qquad\text{as }k\to\infty.
\end{equation}
Recall that $\ll$ means that the ratio of the left-hand side to the right-hand side tends to zero. By~\cref{eq:transport-rate}, the scaling implies $\theta_k/\epsilon_k\to0$ almost surely, i.e., transport moves points much less than the connectivity radius. Moreover, $k\epsilon_k^3/\log k\to\infty$, i.e., the expected node degree, of order $k\epsilon_k^3$, grows faster than $\log k$. Up to constants, $(\log k/k)^{1/3}$ is the connectivity threshold of random geometric graphs in $\R^3$~\cite{Penrose2003}.

\emph{Concentration.} We apply \cref{lem:concentration} with $\epsilon=\epsilon_k$ to kernels $a_k$ whose constant $M$ does not depend on $k$, and denote the corresponding averages by $A_k$ and $\bar A_k$. Under~\cref{eq:scaling}, with probability one,
\begin{equation}\label{eq:concentration}
    \max_{\vec x\in\setNode}|A_k(\vec x)-\bar A_k(\vec x)|\to0,
    \qquad
    \frac1k\sum_{\vec x\in\setNode}\bar A_k(\vec x)-\int_\Omega\bar A_k\rho\,\mathrm d\vec x\to0.
\end{equation}
Indeed, for fixed $t>0$, the bound in \cref{lem:concentration} is summable in $k$, since $k\epsilon_k^3/\log k\to\infty$, so the Borel--Cantelli lemma for $t=1/m$, $m\in\mathbb N$, gives the first claim. The second follows in the same way from Hoeffding's inequality, since $|\bar A_k|\le CM$.

For $a_k(\vec x,\vec y)\coloneqq c_\eta\epsilon_k^{-1}\eta_{\epsilon_k}(|\vec y-\vec x|)\,|\vec y-\vec x|$ and $M=c_\eta$, we call $\deg_k\coloneqq A_k$ the rescaled node degree. Since $\bar A_k\le c_\eta\rho_\mathrm{max}\int_{B_1(\vec 0)}|\vec z|\,\mathrm d\vec z=8\pi\rho_\mathrm{max}$, \cref{eq:concentration} gives, with probability one,
\begin{equation}\label{eq:degree-bound}
    \max_{\vec x\in\setNode}\deg_k(\vec x)\le8\pi\rho_\mathrm{max}+1
    \qquad\text{for all sufficiently large }k.
\end{equation}

\emph{Compactness.} Finally, we use the compactness result of the scalar theory. For a nodal vector $\nvv\in(\R^m)^{\setNode}$, let
\begin{equation}\label{eq:dirichlet-energy}
    \mathcal H_{k,\epsilon_k}(\nvv)\coloneqq\frac1{k(k-1)\epsilon_k^2}
    \sum_{\vec x\in\setNode}\sum_{\vec y\in\setNode\setminus\{\vec x\}}
    \eta_{\epsilon_k}(|\vec y-\vec x|)\,
    |\nvv(\vec y)-\nvv(\vec x)|^2
\end{equation}
be the unweighted graph Dirichlet energy, applied componentwise.

\begin{proposition}[{\cite{GarciaTrillos2018}}]\label{prop:scalar-compactness}
Let~\cref{eq:scaling} hold. With probability one, every sequence
$\underline v_k\in\R^{\setNode}$ with $\sup_k(\|\underline v_k\|_{L^2(\nu_k)}+\mathcal H_{k,\epsilon_k}(\underline v_k))<\infty$ 
is relatively compact in $TL^2$, and its limit points lie in $H^1(\Omega)$.
\end{proposition}

\subsection{Main results}\label{sec:main}

The main results hold under the following assumptions.

\begin{assumption}[Data and scaling]\label{ass:gamma}
In addition to the standing assumptions of \cref{sec:modelproblem}, let the following hold.
\begin{enumerate}
\item[(a)] The material tensors $\vec C_\mathrm u,\vec C_\mathrm r$ are continuous on $\mathbb S^2$.
\item[(b)] The Dirichlet nodes are $\setNodeD\coloneqq\{\vec x\in\setNode\with\operatorname{dist}(\vec x,\partial\Omega)\le\epsilon_k\}$, the Dirichlet data in~\cref{eq:timo_dir} are the nodal values of Lipschitz fields $\uD,\rD\colon\overline\Omega\to\R^3$, denoted by the same symbols, and $\vf_\mathrm u,\vf_\mathrm r\in\mathcal C^0(\overline U;\R^3)$.
\item[(c)] The radii $\epsilon_k$ satisfy~\cref{eq:scaling}.
\end{enumerate}
\end{assumption}

Assumption (a) holds for the fiber laws \cref{eq:fiber-laws}, and (b) fixes the Dirichlet nodes as in~\cref{fig:setting}; cf.~\cite[Sec.~5.5]{CalderCoV} for the scalar case.

\begin{remark}[Connectedness]\label{rem:connected}
Under~\cref{eq:scaling}, with probability one there is a $k_0$ such that $4\theta_k\le\epsilon_k$ for all $k\ge k_0$. For such $k$, the graph $\graph$ is connected: $\Omega$ is connected and $|T_k\vec p-T_k\vec q|\le\epsilon_k/2+2\theta_k\le\epsilon_k$ for all $\vec p,\vec q\in\Omega$ with $|\vec p-\vec q|\le\epsilon_k/2$. Moreover, $\setNodeD\neq\emptyset$, since $T_k$ maps points at distance less than $\epsilon_k/2$ from $\partial\Omega$ to nodes at distance at most $3\epsilon_k/4$. Hence, for $k\ge k_0$, the connectedness assumed in~\cref{sec:geometry} holds, and \cref{eq:discrete-min-problem} has a unique solution by \cref{sec:discrete-energy}.
\end{remark}

A limit in $TL^2$ is in general only an $L^2$ field, so we need $\mathfrak E_0$ on all of $L^2(\Omega;\R^3)^2$. For $(\vu,\vr)\in H^1(\Omega;\R^3)^2$, the energy $\mathfrak E_0(\vu,\vr)$ is given by \cref{eq:local-energy-def} with weak gradients. Otherwise, we set $\mathfrak E_0(\vu,\vr)\coloneqq+\infty$.

\begin{theorem}[Compactness and $\Gamma$-convergence]\label{thm:gamma}
Let \cref{ass:gamma}(a) and~(c) hold. With probability one, the following holds.
\begin{enumerate}
\item[(a)] \emph{Compactness.} Every sequence of nodal vectors with
\begin{equation}\label{eq:bounded}
    \sup_k\Big(\mathfrak E_{k,\epsilon_k}(\nvu_k,\nvr_k)
    +\|\nvu_k\|_{L^2(\nu_k)}^2
    +\|\nvr_k\|_{L^2(\nu_k)}^2\Big)<\infty
\end{equation}
is relatively compact in $TL^2$, and its limit points lie in $H^1(\Omega;\R^3)^2$.
\item[(b)] \emph{Lower bound.} If $(\nu_k,\nvu_k,\nvr_k)\to(\nu,\vu,\vr)$ in $TL^2$, then
\begin{equation}\label{eq:liminf}
    \mathfrak E_0(\vu,\vr)
    \le\liminf_{k\to\infty}\mathfrak E_{k,\epsilon_k}(\nvu_k,\nvr_k).
\end{equation}
\item[(c)] \emph{Upper bound.} For every $(\vu,\vr)\in L^2(\Omega;\R^3)^2$, there are nodal vectors with $(\nu_k,\nvu_k,\nvr_k)\to(\nu,\vu,\vr)$ in $TL^2$ and
\begin{equation}\label{eq:limsup}
    \limsup_{k\to\infty}\mathfrak E_{k,\epsilon_k}(\nvu_k,\nvr_k)
    \le\mathfrak E_0(\vu,\vr).
\end{equation}
\end{enumerate}
\end{theorem}

By definition, (b) and~(c) state that, almost surely, $\mathfrak E_{k,\epsilon_k}$ $\Gamma$-converges to $\mathfrak E_0$ in $TL^2$. Together with the boundary conditions and the loads, \cref{thm:gamma} yields the convergence of the discrete solutions.

\begin{theorem}[Convergence of the discrete solutions]\label{thm:main}
Let \cref{ass:gamma} hold. With $\bar\psi$ as in \cref{eq:psi-bar}, the heterogeneous anisotropic Cosserat problem
\begin{equation}\label{eq:limit-problem}
    \begin{aligned}
        &\text{minimize}\quad\Pi_0(\vu,\vr)\coloneqq\mathfrak E_0(\vu,\vr)
        -\int_\Omega\rho^2\bar\psi\big(\vf_\mathrm u\cdot\vu+\vf_\mathrm r\cdot\vr\big)\,\mathrm d\vec x\\
        &\text{subject to}\quad(\vu-\uD,\vr-\rD)\in H^1_0(\Omega;\R^3)^2
    \end{aligned}
\end{equation}
has a unique solution $(\vu^*,\vr^*)$. With probability one, the nodal vectors of the solutions $(\vu_h,\vr_h)$ of~\cref{eq:discrete-min-problem} satisfy
\[
    (\nu_k,\nvu_h,\nvr_h)\to(\nu,\vu^*,\vr^*)
    \text{ in }TL^2,\qquad
    \mathfrak E_{k,\epsilon_k}(\nvu_h,\nvr_h)
    \to\mathfrak E_0(\vu^*,\vr^*).
\]
\end{theorem}

\begin{remark}[Limit equations]\label{rem:main}
\Cref{thm:gamma,thm:main} are the upper horizontal arrows of~\cref{fig:continuum-limit}. By \cref{sec:local-ops}, \cref{eq:limit-problem} has the weak Euler--Lagrange equations
\[
    \mathcal L^\mathrm u(\vu^*,\vr^*)=-\bar\psi\rho\vf_\mathrm u,\qquad
    \mathcal L^\mathrm r(\vu^*,\vr^*)=-\bar\psi\rho\vf_\mathrm r
    \qquad\text{in }\Omega.
\]
These are the formal limit of~\cref{eq:discrete-problem}, whose right-hand sides converge to $-\bar\psi\rho\vf_\bullet$.

\end{remark}

\begin{remark}[Role of the shear stiffness]\label{rem:shear}
For axial stiffness only (cf.~\cite{Almi2026}), $\vec C_\mathrm u(\vec i)=c_\mathrm a\,\vec i\otimes\vec i$, the field $\vu(\vec x)=\vec W\vec x$ with skew-symmetric $\vec W\neq\vec 0$ and $\vr=\vec 0$ has zero energy, since $\vec i\cdot\vec W\vec i=0$, although $\vu$ is not constant. Compactness would then require a nonlocal Korn inequality. For Timoshenko beams, $\psi\vec C_\mathrm u$ is uniformly positive definite by \cref{eq:aniso-bounds,eq:boundCnm}, so the energy and $\|\nvr\|_{L^2(\nu_k)}$ bound $\mathcal H_{k,\epsilon_k}(\nvu)$.
\end{remark}

\begin{figure}[ht]
\centering
\begin{tikzpicture}[>=stealth,
every node/.style={inner sep=2pt, font=\small},
ecard/.style={draw=NavyBlue!55, fill=NavyBlue!6, rounded corners=2pt, inner sep=3pt, minimum width=26mm, minimum height=8.5mm, align=center},
var/.style={->, thick, NavyBlue},
lim/.style={font=\footnotesize, align=center}]
\node[ecard] (Ek) at (1.55,0)  {$\mathfrak E_{k,\epsilon_k}$\\[-1pt]\footnotesize\textsc{graph energy}};
\node[ecard] (Ee) at (6.3,0)   {$\mathfrak E_{\epsilon_k}$\\[-1pt]\footnotesize\textsc{nonlocal energy}};
\node[ecard] (E0) at (11.05,0) {$\mathfrak E_0$\\[-1pt]\footnotesize\textsc{local energy}};
\draw[var, rounded corners=3pt] (Ek.north) -- ++(0,0.45) -| node[pos=0.25, above, black, lim] {\textsc{lower bound}} (E0.north);
\draw[var] ([yshift=2.2mm]Ek.east) -- node[above, black, lim] {transport maps} ([yshift=2.2mm]Ee.west);
\draw[var] ([yshift=2.2mm]Ee.east) -- node[above, black, lim] {mollification} ([yshift=2.2mm]E0.west);
\draw[var, dashed] ([yshift=-2.2mm]Ek.east) -- node[below, black, lim] {concentration} ([yshift=-2.2mm]Ee.west);
\draw[var, dashed] ([yshift=-2.2mm]Ee.east) -- node[below, black, lim] {dominated\\[-2pt]convergence} ([yshift=-2.2mm]E0.west);
\draw[var, dashed, rounded corners=3pt] (Ek.south) -- ++(0,-0.7) -| node[pos=0.25, below, black, lim] {\textsc{upper bound}} (E0.south);
\end{tikzpicture}
\caption{Both bounds behind \cref{thm:gamma} pass through the nonlocal energy: the lower bound (solid) via transport maps and mollification, and the upper bound (dashed) via concentration and dominated convergence.}
\label{fig:gamma-bounds}
\end{figure}
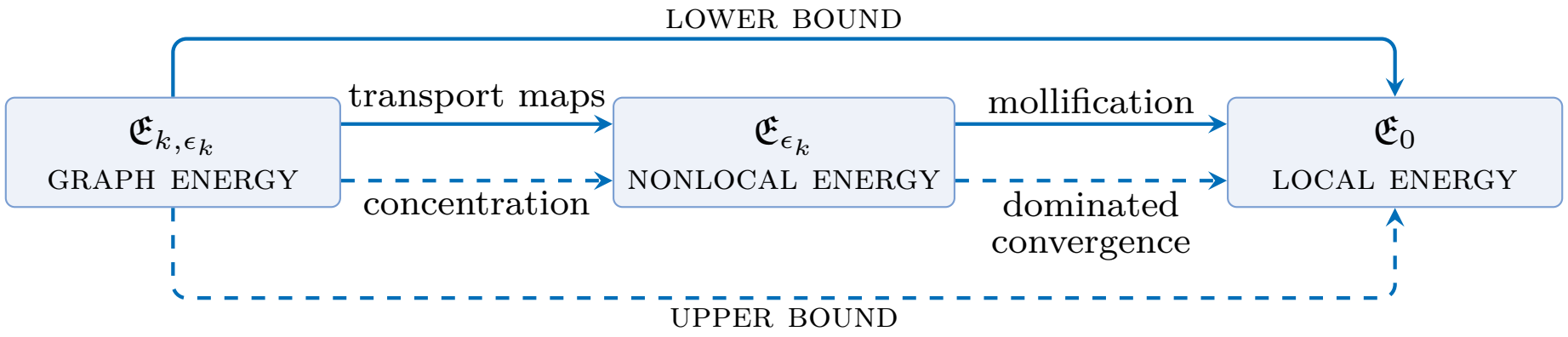

The proofs follow the usual route of $\Gamma$-convergence; see \cref{fig:gamma-bounds}. Two steps differ from the scalar theory. For compactness, the shear stiffness replaces a nonlocal Korn inequality (\cref{rem:shear}). For the lower bound, transport changes the direction and the midpoint of a pair, on which $\vec C_\bullet$ and $\psi$ depend, and, because of the rotation term, the strain is not merely rescaled but picks up an additive error. 

\subsection{Proof of \texorpdfstring{\cref{thm:gamma}}{the Gamma-convergence result}}\label{sec:proof-gamma}

For $\chi$ as in \cref{sec:nonlocal-to-local} and $\epsilon>0$, let $\mathfrak E_\epsilon^\chi$ denote the nonlocal energy \cref{eq:nonlocal-energy-def}, extended to fields in $L^2(\Omega;\R^3)$, with $\eta$ replaced by $\chi$ in \cref{eq:aniso-kernel} and the same constant $c_\eta$, and for $\zeta>0$, let $J_\zeta$ be a standard mollifier supported in $B_\zeta(\vec 0)$.
We prove the two estimates behind the lower bound in \cref{thm:gamma}(b), the solid arrows in \cref{fig:gamma-bounds}.

\emph{Discrete-to-nonlocal lower bound.} We compare the graph energy with the nonlocal energy of the lifts, as in~\cite[Sec.~5.1]{GarcaTrillos2015}. Transport changes the length and the direction of a pair $(\vec x,\vec y)$ by $\mathcal O(\theta_k/|\vec y-\vec x|)$, which is small only if $|\vec y-\vec x|\gg\theta_k$, and it moves the midpoint, at which $\psi$ is evaluated, by at most $\theta_k$. We therefore discard pairs closer than $\tau\epsilon_k$ and use the kernel $\chi_\tau\coloneqq\mathds 1_{[\tau,1-\tau]}$ for $\tau\in(0,1/4)$.

\begin{lemma}[Discrete-to-nonlocal lower bound]\label{lem:lower-discrete}
Under \cref{ass:gamma}(a), there are a constant $C$ and a nondecreasing function $\omega\colon[0,1/4]\to[0,1]$ with $\omega(t)\to0$ as $t\to0$, depending only on $\rho_\mathrm{max}$, $\psi$, $\vec C_\mathrm u$, and $\vec C_\mathrm r$, such that the following holds. Let $\tau\in(0,1/4)$, $4\theta_k\le\tau\epsilon_k$, and $q_k\coloneqq\theta_k/(\tau\epsilon_k)$. Then, for all nodal vectors $\nvu,\nvr$,
\begin{equation}\label{eq:lower-discrete}
    \mathfrak E_{k,\epsilon_k}(\nvu,\nvr)
    \ge\big(1-\omega(q_k)\big)\,\mathfrak E_{\epsilon_k}^{\chi_\tau}(\tilde{\vu},\tilde{\vr})
    -C\,q_k\,\|\tilde{\vr}\|_{L^2(\Omega)}^2.
\end{equation}
\end{lemma}

\begin{proof}
\resetproofsteps
\proofstep{Transport}\label{step:ld-transport} For $\vec x,\vec y\in\Omega$, let
\[
    h\coloneqq|\vec y-\vec x|,\quad h_k\coloneqq|T_k\vec y-T_k\vec x|,\quad
    \vec i\coloneqq\frac{\vec y-\vec x}h,\quad
    \vec i_k\coloneqq\frac{T_k\vec y-T_k\vec x}{h_k},
\]
and let $\vec m\coloneqq\vec m_{\vec x\vec y}$ and $\vec m_k\coloneqq\vec m_{T_k\vec x\,T_k\vec y}$ be the midpoints. By~\cref{eq:pushforward}, applied to the summand of~\cref{eq:graph-energy}, extended by zero on the diagonal, $\mathfrak E_{k,\epsilon_k}(\nvu,\nvr)$ equals
\[
    \frac k{k-1}\,\frac{c_\eta}{2\epsilon_k}\iint_{\{T_k\vec x\ne T_k\vec y\}}
    \eta_{\epsilon_k}(h_k)\,\psi(\vec m_k,\vec i_k)\,h_k\,w^\mathrm d(\nvu,\nvr)(T_k\vec x,T_k\vec y)
    \,\mathrm d\nu(\vec y)\,\mathrm d\nu(\vec x).
\]
Since the integrand is nonnegative, we may drop the factor $k/(k-1)\ge1$ and keep only pairs with $\tau\epsilon_k\le h\le(1-\tau)\epsilon_k$. For these, $|h_k-h|\le2\theta_k\le\tau\epsilon_k/2\le h/2$, so $h_k\le\epsilon_k$ and $\eta_{\epsilon_k}(h_k)=\epsilon_k^{-3}$. Moreover,
\[
    \Big|\frac{h}{h_k}-1\Big|\le4q_k,\qquad|\vec i_k-\vec i|\le4q_k,\qquad|\vec m_k-\vec m|\le\theta_k\le q_k,
\]
where the second bound follows from $\big|\frac{\vec\xi}{|\vec\xi|}-\frac{\vec\xi'}{|\vec\xi'|}\big|\le\frac{2|\vec\xi-\vec\xi'|}{|\vec\xi'|}$ for nonzero $\vec\xi,\vec\xi'\in\R^3$, applied with $\vec\xi=T_k\vec y-T_k\vec x$ and $\vec\xi'=\vec y-\vec x$, and the third from $\tau\epsilon_k\le1$.

\proofstep{Comparison of the integrands}\label{step:ld-compare} The kept pairs are those with $\chi_\tau(h/\epsilon_k)=1$, so it remains to compare $\psi\,h_k\,w^\mathrm d(\nvu,\nvr)$ at $(T_k\vec x,T_k\vec y)$ with $\psi\,h\,w^\mathrm d(\tilde{\vu},\tilde{\vr})$ at $(\vec x,\vec y)$. Since $\tilde{\vr}(\vec x)=\nvr(T_k\vec x)$, the curvature is only rescaled by $h/h_k$, whereas the strain picks up an additive error,
\[
    \vec\gamma^\mathrm d(\nvu,\nvr)(T_k\vec x,T_k\vec y)
    =\frac h{h_k}\vec\gamma^\mathrm d(\tilde{\vu},\tilde{\vr})(\vec x,\vec y)
    +\vec g,\qquad
    \vec g\coloneqq\Big(\vec i_k-\frac h{h_k}\vec i\Big)\times\bar{\vr},
\]
where $\bar{\vr}\coloneqq\frac12(\tilde{\vr}(\vec x)+\tilde{\vr}(\vec y))$ and $|\vec g|\le(|\vec i_k-\vec i|+|1-h/h_k|)\,|\bar{\vr}|\le8q_k|\bar{\vr}|$.

The tensors in $w^\mathrm d(\nvu,\nvr)(T_k\vec x,T_k\vec y)$ are evaluated at $\vec i_k$ instead of $\vec i$, and the weight at $(\vec m_k,\vec i_k)$ instead of $(\vec m,\vec i)$. By \cref{ass:gamma}(a) and the continuity of $\psi$, $\vec C_\bullet$ and $\psi$ are uniformly continuous, and they are bounded below by \cref{eq:boundCnm,eq:aniso-bounds}. Hence there is a nondecreasing $\omega_0\colon[0,1/4]\to[0,1]$ with $\omega_0(t)\to0$ as $t\to0$ such that, for all $\vec\xi\in\R^3$ and $\bullet\in\{\mathrm u,\mathrm r\}$,
\begin{equation}\label{eq:direction-change}
    \vec\xi^\top\vec C_\bullet(\vec i_k)\vec\xi
    \ge\big(1-\omega_0(q_k)\big)\,\vec\xi^\top\vec C_\bullet(\vec i)\vec\xi,
    \qquad
    \psi(\vec m_k,\vec i_k)\ge\big(1-\omega_0(q_k)\big)\,\psi(\vec m,\vec i).
\end{equation}

\proofstep{Conclusion} \label{step:ld-conclusion} For the strain, we expand the square and use Young's inequality for symmetric positive semidefinite $\vec C$, $2|\vec\xi^\top\vec C\vec g|\le q_k\vec\xi^\top\vec C\vec\xi+q_k^{-1}\vec g^\top\vec C\vec g$:
\[
    (\vec\xi+\vec g)^\top\vec C_\mathrm u(\vec i_k)(\vec\xi+\vec g)
    \ge(1-q_k)\,\vec\xi^\top\vec C_\mathrm u(\vec i_k)\vec\xi
    -q_k^{-1}c_{\mathrm u,\mathrm{max}}|\vec g|^2
    \qquad\text{for all }\vec\xi\in\R^3.
\]
We apply this with $\vec\xi=(h/h_k)\,\vec\gamma^\mathrm d(\tilde{\vu},\tilde{\vr})(\vec x,\vec y)$, use \cref{eq:direction-change}, and multiply by $h_k/2$ and by $\psi(\vec m_k,\vec i_k)\le\psi_\mathrm{max}$. With $h_k(h/h_k)^2=h^2/h_k\ge(1-4q_k)h$, $h_k\le\epsilon_k$, $|\vec g|\le8q_k|\bar{\vr}|$, and $\omega(q)\coloneqq1-(1-q)(1-4q)(1-\omega_0(q))^2$, we obtain
\begin{align*}
    \psi(\vec m_k,\vec i_k)\,h_k\,w^\mathrm d(\nvu,\nvr)(T_k\vec x,T_k\vec y)
    &\ge\big(1-\omega(q_k)\big)\,\psi(\vec m,\vec i)\,h\,w^\mathrm d(\tilde{\vu},\tilde{\vr})(\vec x,\vec y)\\
    &\qquad-32c_{\mathrm u,\mathrm{max}}\psi_\mathrm{max}\,q_k\,\epsilon_k\,|\bar{\vr}|^2.
\end{align*}
Multiplying by $\frac12c_\eta\epsilon_k^{-4}\chi_\tau(h/\epsilon_k)$ and integrating against $\mathrm d\nu(\vec y)\,\mathrm d\nu(\vec x)$ gives \cref{eq:lower-discrete}: by $\rho\le\rho_\mathrm{max}$ and $|B_{\epsilon_k}(\vec x)|=\frac{4\pi}3\epsilon_k^3$, the last term integrates to at most $Cq_k\|\tilde{\vr}\|_{L^2(\Omega)}^2$.
\end{proof}

\emph{Nonlocal-to-local lower bound.} The Taylor expansion in the proof of~\cref{lem:nonlocal-to-local} requires smooth fields, so we apply it to mollified $L^2$ fields, as in~\cite[Sec.~4.1]{GarcaTrillos2015}.

\begin{lemma}[Nonlocal-to-local lower bound]\label{lem:lower-local}
Let $\chi\colon[0,\infty)\to[0,\infty)$ be bounded with $\supp\chi\subset[0,1]$, and let $\epsilon_k\to0$. If $(\vv_k,\vs_k)\to(\vu,\vr)$ in $L^2(\Omega;\R^3)^2$ with $(\vu,\vr)\in H^1(\Omega;\R^3)^2$, then
\[
    \liminf_{k\to\infty}\mathfrak E_{\epsilon_k}^\chi(\vv_k,\vs_k)
    \ge\alpha_\chi\,\mathfrak E_0(\vu,\vr).
\]
\end{lemma}

\begin{proof}
\resetproofsteps
With $\vec y=\vec x+\epsilon\vec z$ in~\cref{eq:nonlocal-energy-def} and $\vec i\coloneqq\vec z/|\vec z|$, the energy $\mathfrak E_\epsilon^\chi(\vv,\vs)$ equals
\begin{equation}\label{eq:nonlocal-substituted}
    \frac{c_\eta}2\int_\Omega\int_{B_1(\vec 0)}\chi(|\vec z|)\,|\vec z|\,\psi\Big(\vec x+\frac\epsilon2\vec z,\vec i\Big)\,w^\mathrm d(\vv,\vs)(\vec x,\vec x+\epsilon\vec z)\,\rho(\vec x)\rho(\vec x+\epsilon\vec z)\,\mathrm d\vec z\,\mathrm d\vec x,
\end{equation}
where the integrand is set to zero if $\vec x+\epsilon\vec z\notin\Omega$. Fix an open set $\Omega'$ whose closure is contained in $\Omega$, let $0<\epsilon<\zeta<\frac13\operatorname{dist}(\Omega',\partial\Omega)$, and let $\vv^\zeta\coloneqq J_\zeta*\vv$ and $\vs^\zeta\coloneqq J_\zeta*\vs$. Since the integrand is nonnegative, we may restrict the outer integral to $\Omega'-\vec\xi$ for $\vec\xi\in B_\zeta(\vec 0)$, shift by $\vec\xi$, and average over $\vec\xi$ with weight $J_\zeta(\vec\xi)$. The strains are linear in the fields and $w^\mathrm d$ is convex in the strains, so by Jensen's inequality the average of $w^\mathrm d(\vv,\vs)(\vec x-\vec\xi,\vec x-\vec\xi+\epsilon\vec z)$ is at least $w^\mathrm d(\vv^\zeta,\vs^\zeta)(\vec x,\vec x+\epsilon\vec z)$. By the uniform continuity of $\rho$ and $\psi$ and their positive lower bounds, the shifted weights are at least $(1-c_\zeta)\rho(\vec x)^2\psi(\vec x,\vec i)$, with $c_\zeta\to0$ as $\zeta\to0$. Hence
\[
    \mathfrak E_\epsilon^\chi(\vv,\vs)
    \ge(1-c_\zeta)\frac{c_\eta}2\int_{\Omega'}\rho(\vec x)^2\int_{B_1(\vec 0)}\chi(|\vec z|)\,|\vec z|\,\psi(\vec x,\vec i)\,w^\mathrm d(\vv^\zeta,\vs^\zeta)(\vec x,\vec x+\epsilon\vec z)\,\mathrm d\vec z\,\mathrm d\vec x.
\]
We apply this with $\epsilon=\epsilon_k<\zeta$ to $(\vv_k,\vs_k)$. Mollification maps $L^2(\Omega)$ continuously into $\mathcal C^2(\overline{\Omega'+B_\zeta(\vec 0)})$, so the difference quotients in~\cref{eq:discrete-strains} of $(\vv_k^\zeta,\vs_k^\zeta)$ converge uniformly to the strains~\cref{eq:strains} of $(\vu^\zeta,\vr^\zeta)$. With~\cref{eq:local-energy-def,eq:polar}, we obtain
\[
    \liminf_{k\to\infty}\mathfrak E_{\epsilon_k}^\chi(\vv_k,\vs_k)
    \ge(1-c_\zeta)\,\alpha_\chi\,\mathfrak E_0(\vu^\zeta,\vr^\zeta;\Omega'),
\]
where $\mathfrak E_0(\cdot\,;\Omega')$ denotes~\cref{eq:local-energy-def} with the outer integral restricted to $\Omega'$. As $\zeta\to0$, the mollified fields converge to $(\vu,\vr)$ in $H^1(\Omega')$, on which $\mathfrak E_0(\cdot\,;\Omega')$ is continuous. Monotone convergence along increasing sets $\Omega'$ with union $\Omega$ gives the claim.
\end{proof}

For the upper bound, the dashed arrows in \cref{fig:gamma-bounds}, we first show that the nodal values of Lipschitz fields recover the energy, as for scalar energies~\cite{GarcaTrillos2015,GarciaTrillos2018}.

\begin{lemma}[Nodal values of Lipschitz fields]\label{lem:nodal}
Let~\cref{eq:scaling} hold, and let $\vu,\vr\colon\overline\Omega\to\R^3$ be Lipschitz with nodal vectors $\nvu,\nvr$. Then, with probability one, $(\nu_k,\nvu,\nvr)\to(\nu,\vu,\vr)$ in $TL^2$ and
\begin{equation}\label{eq:recovery}
    \mathfrak E_{k,\epsilon_k}(\nvu,\nvr)\to\mathfrak E_0(\vu,\vr).
\end{equation}
\end{lemma}

\begin{proof}
By \cref{prop:transport}, $\theta_k\to0$ almost surely. Since $|\tilde{\vu}-\vu|\le\operatorname{Lip}(\vu)\theta_k$, and likewise for $\vr$, the lifts converge uniformly, and the convergence in $TL^2$ follows from \cref{prop:TL2}. 
For the energy, we write \cref{eq:graph-energy} as $\mathfrak E_{k,\epsilon_k}(\nvu,\nvr)=\frac1k\sum_{\vec x\in\setNode}A_k(\vec x)$ in the notation of \cref{eq:concentration} with
\[
    a_k(\vec x,\vec y)\coloneqq\frac{c_\eta}{2\epsilon_k}\,\eta_{\epsilon_k}^\psi(\vec x,\vec y)\,
    |\vec y-\vec x|\,w^\mathrm d(\vu,\vr)(\vec x,\vec y),
\]
and $\int_\Omega\bar A_k\rho\,\mathrm d\vec x=\mathfrak E_{\epsilon_k}(\vu,\vr)$. Since $|\vec\gamma^\mathrm d|\le\operatorname{Lip}(\vu)+\|\vr\|_{L^\infty(\Omega)}$ and $|\vec\kappa^\mathrm d|\le\operatorname{Lip}(\vr)$, the pair density is bounded by $C\|(\vu,\vr)\|_{\mathrm{Lip}}^2$, so $|a_k|\le M\epsilon_k^{-3}\mathds 1_{[0,\epsilon_k]}(|\vec y-\vec x|)$ for some $M$. By \cref{eq:concentration}, $\mathfrak E_{k,\epsilon_k}(\nvu,\nvr)-\mathfrak E_{\epsilon_k}(\vu,\vr)\to0$ almost surely.
Finally, by Rademacher's theorem and the continuity of $\psi$, the integrand in~\cref{eq:nonlocal-substituted} with $\chi=\eta$ is bounded and converges for almost every $\vec x$ and every $\vec z$ to
\[
    \eta(|\vec z|)\,|\vec z|\,\psi\Big(\vec x,\frac{\vec z}{|\vec z|}\Big)\,w(\vu,\vr)\Big(\vec x,\frac{\vec z}{|\vec z|}\Big)\,\rho(\vec x)^2 .
\]
Dominated convergence and~\cref{eq:polar} give~\cref{eq:recovery}.
\end{proof}

\begin{proof}[Proof of \cref{thm:gamma}]
\resetproofsteps
We fix a countable set $\mathcal W\subset\mathcal C^\infty(\overline\Omega;\R^3)^2$ that is dense in $H^1(\Omega;\R^3)^2$ and work on the event of probability one on which \cref{prop:transport,prop:scalar-compactness}, \cref{eq:degree-bound}, and the conclusions of \cref{lem:nodal} for all pairs in $\mathcal W$ hold.

\proofstep{Compactness}\label{step:compactness} Let a sequence of nodal vectors satisfy~\cref{eq:bounded}. By \cref{prop:scalar-compactness}, applied componentwise, it suffices to bound $\mathcal H_{k,\epsilon_k}(\nvr_k)$ and $\mathcal H_{k,\epsilon_k}(\nvu_k)$.

Only pairs with $h\coloneqq|\vec y-\vec x|\le\epsilon_k$ contribute to \cref{eq:graph-energy}. For those, \cref{eq:aniso-bounds} gives $\eta_{\epsilon_k}^\psi\ge\psi_\mathrm{min}\eta_{\epsilon_k}$, and \cref{eq:boundCnm} gives $h\,w^\mathrm d\ge\frac12c_{\mathrm r,\mathrm{min}}h^{-1}|\nvr(\vec y)-\nvr(\vec x)|^2\ge\frac12c_{\mathrm r,\mathrm{min}}\epsilon_k^{-1}|\nvr(\vec y)-\nvr(\vec x)|^2$. Summation yields
\begin{equation}\label{eq:dirichlet-r}
    c_\eta c_{\mathrm r,\mathrm{min}}\psi_\mathrm{min}\,\mathcal H_{k,\epsilon_k}(\nvr)
    \le4\,\mathfrak E_{k,\epsilon_k}(\nvu,\nvr).
\end{equation}
For the displacements, we write the difference quotient of $\nvu$ as $\vec\gamma^\mathrm d-\vec i\times\bar{\vr}$ with $\bar{\vr}\coloneqq\frac12(\nvr(\vec x)+\nvr(\vec y))$. Since $\vec C_\mathrm u$ is positive definite on all of $\R^3$, not only axially,
\[
    \frac{|\nvu(\vec y)-\nvu(\vec x)|^2}{h^2}
    \le2|\vec\gamma^\mathrm d|^2+2|\bar{\vr}|^2
    \le\frac4{c_{\mathrm u,\mathrm{min}}}w^\mathrm d+|\nvr(\vec x)|^2+|\nvr(\vec y)|^2.
\]
We multiply by $\frac{c_\eta}{2k(k-1)\epsilon_k}\eta_{\epsilon_k}(h)\,h$, use $h^{-1}\ge\epsilon_k^{-1}$ on the left-hand side and $\eta_{\epsilon_k}(h)\le\psi_\mathrm{min}^{-1}\eta_{\epsilon_k}^\psi(\vec x,\vec y)$ in the first term on the right-hand side, and sum over all pairs. With the rescaled node degree $\deg_k$ from \cref{sec:setting}, we obtain
\begin{equation}\label{eq:dirichlet-u}
    c_\eta\,\mathcal H_{k,\epsilon_k}(\nvu)
    \le\frac8{c_{\mathrm u,\mathrm{min}}\psi_\mathrm{min}}\,\mathfrak E_{k,\epsilon_k}(\nvu,\nvr)
    +2\max_{\vec x\in\setNode}\deg_k(\vec x)\,
    \|\nvr\|_{L^2(\nu_k)}^2.
\end{equation}
The rescaled degree is bounded by~\cref{eq:degree-bound}, so both Dirichlet energies are bounded under~\cref{eq:bounded}.

\proofstep{Lower bound}\label{step:lower} Let $(\nu_k,\nvu_k,\nvr_k)\to(\nu,\vu,\vr)$ in $TL^2$. 
We may assume that the $\liminf$ in~\cref{eq:liminf} is a finite limit. Then \cref{eq:bounded} holds, since the $L^2(\nu_k)$-norms converge, and \cref{step:compactness} gives $(\vu,\vr)\in H^1(\Omega;\R^3)^2$.
Fix $\tau\in(0,1/4)$. Since $\theta_k/\epsilon_k\to0$, \cref{lem:lower-discrete} applies for large $k$, and its remainder vanishes because $\|\tilde{\vr}_k\|_{L^2(\Omega)}$ is bounded. \Cref{lem:lower-local} with $(\vv_k,\vs_k)=(\tilde{\vu}_k,\tilde{\vr}_k)$ gives $\liminf_k\mathfrak E_{k,\epsilon_k}(\nvu_k,\nvr_k) \ge\alpha_{\chi_\tau}\mathfrak E_0(\vu,\vr)$. The left-hand side does not depend on $\tau$, and $\alpha_{\chi_\tau}=(1-\tau)^4-\tau^4\to1$ as $\tau\to0$, so letting $\tau\to0$ gives~\cref{eq:liminf}.

\proofstep{Upper bound}\label{step:upper} For $(\vu,\vr)\in H^1(\Omega;\R^3)^2$, choose $(\vu^m,\vr^m)\in\mathcal W$ with $(\vu^m,\vr^m)\to(\vu,\vr)$ in $H^1(\Omega;\R^3)^2$. By \cref{lem:nodal}, the nodal vectors of each $(\vu^m,\vr^m)$ converge to it in $TL^2$, and their energies converge to $\mathfrak E_0(\vu^m,\vr^m)$. Since $\mathfrak E_0$ is continuous on $H^1$, a diagonal sequence converges to $(\vu,\vr)$ in $TL^2$ and satisfies~\cref{eq:limsup}. For $(\vu,\vr)\notin H^1$, we have $\mathfrak E_0(\vu,\vr)=+\infty$, and any $TL^2$-convergent sequence will do, e.g., the cell averages $\nvu_k(\vec x)\coloneqq k\int_{U_{\vec x}}\vu\,\mathrm d\nu$ and $\nvr_k(\vec x)\coloneqq k\int_{U_{\vec x}}\vr\,\mathrm d\nu$.
\end{proof}

\subsection{Proof of \texorpdfstring{\cref{thm:main}}{the main result}}\label{sec:proof}
In addition to \cref{thm:gamma}, the proof needs three ingredients: the boundary values of the limit, a discrete Poincar\'e inequality, and the convergence of the loads.

The discrete problem \cref{eq:discrete-min-problem} is the minimization of
\[
    \Pi_{k,\epsilon_k}(\nvu,\nvr)
    \coloneqq\mathfrak E_{k,\epsilon_k}(\nvu,\nvr)
    -\frac1k\sum_{\vec x\in\setNode}\Big(\nvu(\vec x)\cdot\vf_{\mathrm u,k}(\vec x)
    +\nvr(\vec x)\cdot\vf_{\mathrm r,k}(\vec x)\Big)
\]
over nodal vectors with $\nvu=\uD$ and $\nvr=\rD$ on $\setNodeD$, where
\[
    \vf_{\bullet,k}(\vec x)\coloneqq\frac{c_\eta}{(k-1)\epsilon_k^4}
    \int_\Sigma\psi\,\vf_\bullet\,\varphi_{\vec x}\,\mathrm ds
\]
are the nodal loads in~\cref{eq:discrete-problem}. Indeed, $\Pi_{k,\epsilon_k}=\frac{c_\eta}{k(k-1)\epsilon_k^4}\Pi^\mathrm d$ by~\cref{eq:energy-scaling} and \cref{eq:discrete-potential}. We denote the load term by $\mathfrak F_{k,\epsilon_k}$ and the minimizer by $(\nvu_h,\nvr_h)$; by \cref{rem:connected}, almost surely, it exists and is unique for large $k$.

\begin{lemma}[Boundary values and discrete Poincar\'e inequality]\label{lem:poincare} Let \cref{ass:gamma} hold. With probability one, the following holds.
    \begin{enumerate}
        \item[(a)] If $(\nu_k,\nvv_k,\nvs_k)\to(\nu,\vv,\vs)$ in $TL^2$ with $\nvv_k=\nvs_k=\vec 0$ on $\setNodeD$ and bounded energy, then $(\vv,\vs)\in H^1_0(\Omega;\R^3)^2$. \item[(b)] There are $C$ and $k_0$ such that, for all $k\ge k_0$ and all nodal vectors $\nvv,\nvs$ vanishing on $\setNodeD$,                   \begin{equation}\label{eq:poincare} \|\nvv\|_{L^2(\nu_k)}^2+\|\nvs\|_{L^2(\nu_k)}^2 \le C\,\mathfrak E_{k,\epsilon_k}(\nvv,\nvs).
        \end{equation}
    \end{enumerate}
\end{lemma}

\begin{proof}
\resetproofsteps
We work on an event of probability one on which \cref{prop:transport} and the statements of \cref{thm:gamma} hold, $4\theta_k\le\epsilon_k$ for all large $k$, and \cref{eq:degree-bound} holds.  

\proofstep{Boundary values}\label{step:boundary}
Let $(\nvv_k,\nvs_k)$ and $(\vv,\vs)$ be as in~(a), and let $\hat{\vv}_k$ and $\hat{\vv}$ be the extensions of $\tilde{\vv}_k$ and $\vv$ by zero to $\R^3$. Since the collar $\setNodeD$ has width $\epsilon_k$, pairs across $\partial\Omega$ do not contribute: if $\vec x\in\Omega$ and $\vec y\notin\Omega$ with $|\vec y-\vec x|\le\epsilon_k/2$, then
\[
    \operatorname{dist}(T_k\vec x,\partial\Omega)
    \le\theta_k+\operatorname{dist}(\vec x,\partial\Omega)
    \le\theta_k+|\vec y-\vec x|\le\epsilon_k,
\]
so $T_k\vec x\in\setNodeD$ and $\hat{\vv}_k(\vec x)=\vec 0=\hat{\vv}_k(\vec y)$. Hence
\[
    \epsilon_k^{-5}\int_{\R^3}\int_{\R^3}
    \mathds 1_{[0,\epsilon_k/2]}(|\vec y-\vec x|)\,
    |\hat{\vv}_k(\vec y)-\hat{\vv}_k(\vec x)|^2\,\mathrm d\vec y\,\mathrm d\vec x
    \le\rho_\mathrm{min}^{-2}\,\mathcal H_{k,\epsilon_k}(\nvv_k)\le C,
\]
where we used~\cref{eq:pushforward}, $|T_k\vec y-T_k\vec x|\le\epsilon_k$ for the remaining pairs, and \cref{eq:dirichlet-u,eq:degree-bound}; the $L^2(\nu_k)$-norms are bounded since they converge. As in the proof of \cref{lem:lower-local}, mollifying, substituting $\vec y=\vec x+\epsilon_k\vec z$, and letting $k\to\infty$ bounds $\nabla(J_\zeta*\hat{\vv})$ in $L^2(\R^3)$ uniformly in $\zeta$; here, $\hat{\vv}_k\to\hat{\vv}$ in $L^2(\R^3;\R^3)$ by \cref{prop:TL2}. Hence $\hat{\vv}\in H^1(\R^3;\R^3)$. Since $\hat{\vv}$ vanishes outside the Lipschitz domain $\Omega$, this implies $\vv\in H^1_0(\Omega;\R^3)$; see, e.g.,~\cite{AdamsFournier2003}. The same argument with \cref{eq:dirichlet-r} applies to $\vs$.

\proofstep{Poincar\'e inequality}\label{step:poincare} Suppose that~(b) fails. By homogeneity, there are then $k_j\to\infty$ and nodal vectors $(\nvv_j,\nvs_j)$ vanishing on $\setNodeD$ with unit $L^2(\nu_{k_j})$-norm and $\mathfrak E_{k_j,\epsilon_{k_j}}(\nvv_j,\nvs_j)\to0$. By \cref{thm:gamma}(a), a subsequence converges to some $(\vv,\vs)$ with $\|\vv\|_{L^2(\nu)}^2+\|\vs\|_{L^2(\nu)}^2=1$. By \cref{step:boundary}, $(\vv,\vs)\in H^1_0$, and by \cref{thm:gamma}(b), $\mathfrak E_0(\vv,\vs)=0$. As for the uniqueness of the discrete solution in~\cref{sec:discrete-energy}, this excludes nonzero fields: by~\cref{eq:aniso-bounds,eq:boundCnm}, $\nabla\vs\,\vec i=\vec 0$ for almost every $\vec x$ and $\vec i$, so $\nabla\vs=\vec 0$ and $\vs=\vec 0$; then $\nabla\vv\,\vec i=\vec 0$ gives $\vv=\vec 0$, a contradiction.
\end{proof}

\begin{lemma}[Convergence of the loads]\label{lem:loads}
Let \cref{ass:gamma} hold. With probability one, the nodal loads $\vf_{\bullet,k}$, $\bullet\in\{\mathrm u,\mathrm r\}$, are bounded uniformly in $k$, $\vf_{\bullet,k}\circ T_k\to\bar\psi\rho\vf_\bullet$ in $L^2(\Omega;\R^3)$, and
\[
\mathfrak F_{k,\epsilon_k}(\nvu_k,\nvr_k)\to\int_\Omega\rho^2\bar\psi\big(\vf_\mathrm u\cdot\vu+\vf_\mathrm r\cdot\vr\big)\,\mathrm d\vec x
\]
whenever $(\nu_k,\nvu_k,\nvr_k)\to(\nu,\vu,\vr)$ in $TL^2$.
\end{lemma}

\begin{proof}
We work on an event of probability one on which \cref{prop:transport} and \cref{eq:degree-bound} hold and \cref{eq:concentration} holds for the kernels $a_k$ below.
On an edge between $\vec x$ and $\vec y$, $\varphi_{\vec x}(\vec x+t(\vec y-\vec x))=1-t$ for $t\in[0,1]$. Componentwise, $\vf_{\bullet,k}=A_k$ as in \cref{eq:concentration} with \[     a_k(\vec x,\vec y)\coloneqq\frac{c_\eta}{\epsilon_k}\,\eta_{\epsilon_k}^\psi(\vec x,\vec y)\,|\vec y-\vec x|     \int_0^1(1-t)\,\vf_\bullet\big(\vec x+t(\vec y-\vec x)\big)\,\mathrm dt \] and $M=c_\eta\psi_\mathrm{max}\|\vf_\bullet\|_{L^\infty(U)}$. For $\vec x\in\Omega_{\epsilon_k}$, 
the substitution $\vec y=\vec x+\epsilon_k\vec z$ gives \[     \bar A_k(\vec x)=c_\eta\int_{B_1(\vec 0)}|\vec z|\,\psi\Big(\vec x+\frac{\epsilon_k}2\vec z,\frac{\vec z}{|\vec z|}\Big)\rho(\vec x+\epsilon_k\vec z)\int_0^1(1-t)\,\vf_\bullet(\vec x+t\epsilon_k\vec z)\,\mathrm dt\,\mathrm d\vec z, \] which converges to $(\bar\psi\rho\vf_\bullet)(\vec x)$ uniformly by the uniform continuity of $\psi$, $\rho$ and $\vf_\bullet$ and by \cref{eq:polar}. With \cref{eq:concentration} and $\theta_k\to0$, $\vf_{\bullet,k}\circ T_k\to\bar\psi\rho\vf_\bullet$ uniformly on $\{\vec x\in\Omega\with T_k\vec x\in\Omega_{\epsilon_k}\}$. The complement has measure $\mathcal O(\epsilon_k+\theta_k)$, since $\Omega$ is a Lipschitz domain, and $|\vf_{\bullet,k}|\le\frac12\psi_\mathrm{max}\|\vf_\bullet\|_{L^\infty(U)}\deg_k$ is bounded by \cref{eq:degree-bound}. Hence $\vf_{\bullet,k}\circ T_k\to\bar\psi\rho\vf_\bullet$ in $L^2(\Omega;\R^3)$. By \cref{eq:pushforward}, $\mathfrak F_{k,\epsilon_k}(\nvu_k,\nvr_k)=\int_\Omega(\tilde{\vu}_k\cdot\vf_{\mathrm u,k}\circ T_k+\tilde{\vr}_k\cdot\vf_{\mathrm r,k}\circ T_k)\,\mathrm d\nu$, so \cref{prop:TL2} gives the last claim.
\end{proof}

\begin{proof}[Proof of \cref{thm:main}]
We fix a countable set $\mathcal W_0\subset\mathcal C_c^\infty(\Omega;\R^3)^2$ that is dense in $H^1_0(\Omega;\R^3)^2$. We work on an event of probability one on which the statements of \cref{thm:gamma,lem:poincare,lem:loads} hold and the conclusions of \cref{lem:nodal} hold for the Dirichlet data $(\uD,\rD)$ and for the pairs $(\uD,\rD)+(\vv,\vs)$ with $(\vv,\vs)\in\mathcal W_0$. These are countably many events of probability one.

Let $\underline{\uD},\underline{\rD}$ be the nodal vectors of the Dirichlet data. 
They are admissible, so $\Pi_{k,\epsilon_k}(\nvu_h,\nvr_h)\le\Pi_{k,\epsilon_k}(\underline{\uD},\underline{\rD})\le C$ by \cref{lem:nodal,lem:loads}. The differences $(\nvv_k,\nvs_k)\coloneqq(\nvu_h-\underline{\uD},\nvr_h-\underline{\rD})$ vanish on $\setNodeD$. Since the loads are bounded in $L^2(\nu_k)$ by \cref{lem:loads}, the Poincar\'e inequality \cref{eq:poincare} for the differences shows that the energies and the $L^2(\nu_k)$-norms of the minimizers are bounded. By \cref{thm:gamma}(a), every subsequence has a further subsequence along which $(\nu_k,\nvu_h,\nvr_h)\to(\nu,\vu,\vr)$ in $TL^2$ for some $(\vu,\vr)$. Along it, $(\nu_k,\nvv_k,\nvs_k)\to(\nu,\vu-\uD,\vr-\rD)$ in $TL^2$, so $(\vu-\uD,\vr-\rD)\in H^1_0(\Omega;\R^3)^2$ by \cref{lem:poincare}(a).

Let $(\vu',\vr')$ be admissible in~\cref{eq:limit-problem}. For $(\vu',\vr')-(\uD,\rD)\in\mathcal W_0$, the nodal vectors of $(\vu',\vr')$ satisfy the discrete boundary conditions once $\epsilon_k$ is smaller than the distance of the support to $\partial\Omega$, so by \cref{lem:nodal,lem:loads} they are a recovery sequence for $\Pi_{k,\epsilon_k}$. For general admissible $(\vu',\vr')$, we use density and the diagonal argument in \cref{step:upper} of the proof of \cref{thm:gamma}. With \cref{thm:gamma}(b), \cref{lem:loads}, the minimality of $(\nvu_h,\nvr_h)$, and the recovery sequence $(\nvu_k',\nvr_k')$, we obtain
\[
    \begin{aligned}
        \Pi_0(\vu,\vr)
        &\le\liminf_k\Pi_{k,\epsilon_k}(\nvu_h,\nvr_h)
        \le\limsup_k\Pi_{k,\epsilon_k}(\nvu_h,\nvr_h) \\
        &\le\limsup_k\Pi_{k,\epsilon_k}(\nvu_k',\nvr_k')
        \le\Pi_0(\vu',\vr').
    \end{aligned}
\]
Hence $(\vu,\vr)$ solves~\cref{eq:limit-problem}, which proves existence, and taking $(\vu',\vr')=(\vu,\vr)$ gives $\Pi_{k,\epsilon_k}(\nvu_h,\nvr_h)\to\Pi_0(\vu,\vr)$. The solution is unique: $\mathfrak E_0$ is a quadratic form that is positive on nonzero elements of $H^1_0(\Omega;\R^3)^2$, as shown in the proof of \cref{lem:poincare}, so $\Pi_0$ is strictly convex on the admissible set. Therefore, the whole sequence converges to $(\vu^*,\vr^*)$. Since also the loads converge by \cref{lem:loads}, $\mathfrak E_{k,\epsilon_k}(\nvu_h,\nvr_h)\to\mathfrak E_0(\vu^*,\vr^*)$.
\end{proof}

\begin{remark}[Mixed boundary conditions]\label{rem:mixed}
The proof of \cref{thm:main} extends to Dirichlet conditions, possibly for single components, on a sufficiently regular part $\Gamma_\mathrm D$ of $\partial\Omega$, with $\setNodeD$ the nodes within distance $\epsilon_k$ of $\Gamma_\mathrm D$. \Cref{lem:poincare}(a) then applies locally at $\Gamma_\mathrm D$, and \cref{lem:poincare}(b) requires that the conditions exclude the rigid body motions $\vv(\vec x)=\vec d+\vec c\times\vec x$, $\vs=\vec c$, for which $\mathfrak E_0(\vv,\vs)=0$. The limit satisfies natural boundary conditions on $\partial\Omega\setminus\Gamma_\mathrm D$.
\end{remark}

\subsection{Convergence rate}\label{sec:rate}
\Cref{thm:main} gives no rate. In the scaling regime of \cref{rem:scaling}, we obtain a rate by combining the pointwise consistency of \cref{cor:pointwise-consistency} with a stability estimate in the energy. For pairs of nodal vectors, we write $\|(\nvv,\nvs)\|_{L^2(\nu_k)}^2\coloneqq\|\nvv\|_{L^2(\nu_k)}^2+\|\nvs\|_{L^2(\nu_k)}^2$.

\begin{lemma}[Stability]\label{lem:stability}
Let \cref{ass:gamma} hold. With probability one, there are $C_\mathrm P$ and $k_0$ such that, for all $k\ge k_0$ and $\lambda\ge0$, if nodal vectors $\nvu,\nvr$ vanish on $\setNodeD$ and satisfy $\sum_{\bullet\in\{\mathrm u,\mathrm r\}}|\mathcal L^\bullet_{k,\epsilon_k}(\nvu,\nvr)(\vec x)|\le\lambda$ for all $\vec x\in\setNode\setminus\setNodeD$, then
\begin{equation}\label{eq:stability-energy}
    \mathfrak E_{k,\epsilon_k}(\nvu,\nvr)^{1/2}\le\frac{\sqrt{C_\mathrm P}}2\,\lambda,
    \qquad
    \|(\nvu,\nvr)\|_{L^2(\nu_k)}\le\frac{C_\mathrm P}2\,\lambda.
\end{equation}
\end{lemma}

\begin{proof}
Let $C_\mathrm P$ and $k_0$ be the constants $C$ and $k_0$ of \cref{eq:poincare}. Only nodes in $\setNode\setminus\setNodeD$ contribute to \cref{eq:graph-variation} in the direction $(\nvu,\nvr)$, so Cauchy--Schwarz and \cref{eq:poincare} give
\[
    2\,\mathfrak E_{k,\epsilon_k}(\nvu,\nvr)
    =\langle\delta\mathfrak E_{k,\epsilon_k}(\nvu,\nvr),(\nvu,\nvr)\rangle
    \le\lambda\,\|(\nvu,\nvr)\|_{L^2(\nu_k)}
    \le\lambda\sqrt{C_\mathrm P}\,\mathfrak E_{k,\epsilon_k}(\nvu,\nvr)^{1/2}.
\]
This is the first bound, and \cref{eq:poincare} gives the second.
\end{proof}

\begin{theorem}[Convergence rate]\label{thm:rate}
Let \cref{ass:gamma} hold with $\uD=\vu^*$ and $\rD=\vr^*$ on $\overline\Omega$, let $\psi$ have the regularity assumed in \cref{sec:formal-limit}, let $\vf_\mathrm u,\vf_\mathrm r$ be Lipschitz on $\overline\Omega$, and let the solution of \cref{eq:limit-problem} satisfy $\vu^*,\vr^*\in\mathcal C^3(\overline\Omega;\R^3)$. Set $\lambda_k\coloneqq(\log k/(k\epsilon_k^5))^{1/2}$. With probability one, for some $C$ and $k_0$ and all $k\ge k_0$,
\begin{equation}\label{eq:rate}
    \mathfrak E_{k,\epsilon_k}(\nvu_h-\nvu^*,\nvr_h-\nvr^*)^{1/2}
    +\|(\nvu_h-\nvu^*,\nvr_h-\nvr^*)\|_{L^2(\nu_k)}
    \le C(\epsilon_k+\lambda_k).
\end{equation}
In particular, the error is of order $\epsilon_k$ if $\epsilon_k\ge c(\log k/k)^{1/7}$ for some $c>0$.
\end{theorem}

\begin{proof}
\resetproofsteps
We work on the event of probability one from the proof of \cref{thm:main}, on which \cref{lem:stability} holds. Let $C_1,C_2$ be the constants of \cref{cor:pointwise-consistency}. 

\proofstep{Consistency}\label{step:rate-consistency} Since $\vu^*,\vr^*\in\mathcal C^3(\overline\Omega;\R^3)$, the Euler--Lagrange equations of \cref{rem:main} hold pointwise. Hence $\mathcal L^\bullet_{k,\epsilon_k}(\nvu^*,\nvr^*)+\vf_{\bullet,k}$, the residual of the solution in the nodal balances \cref{eq:discrete-problem}, is the sum of the operator error $\mathcal L^\bullet_{k,\epsilon_k}(\nvu^*,\nvr^*)-\mathcal L^\bullet(\vu^*,\vr^*)$ and the load error $\vf_{\bullet,k}-\bar\psi\rho\vf_\bullet$. 
We bound the operator error by \cref{cor:pointwise-consistency} with $\lambda=(3/C_2)^{1/2}\lambda_k$. This choice is admissible for large $k$, since $\epsilon_k\lambda_k=(\log k/(k\epsilon_k^3))^{1/2}\to0$ by \cref{eq:scaling}, and the exceptional probability is at most $12k^{-2}$. For the load error, $\vf_{\bullet,k}=A_k$ with $a_k$ from the proof of \cref{lem:loads}. For $\vec x\in\Omega_{\epsilon_k}$, the Lipschitz continuity of $\rho$, $\psi(\cdot,\vec i)$ and $\vf_\bullet$ turns the formula for $\bar A_k$ there into $|\bar A_k-\bar\psi\rho\vf_\bullet|\le C\epsilon_k$. \Cref{lem:concentration} with $M=C$ and $t=C'\epsilon_k\lambda_k$, for a suitable constant $C'$, gives $|A_k-\bar A_k|\le C'\epsilon_k\lambda_k$ on $\setNode\cap\Omega_{\epsilon_k}$, again up to probability $12k^{-2}$.
By the Borel--Cantelli lemma, with probability one,
\begin{equation}\label{eq:residual}
    \max_{\vec x\in\setNode\cap\Omega_{\epsilon_k}}\sum_{\bullet\in\{\mathrm u,\mathrm r\}}\big|\mathcal L^\bullet_{k,\epsilon_k}(\nvu^*,\nvr^*)(\vec x)+\vf_{\bullet,k}(\vec x)\big|\le K(\epsilon_k+\lambda_k)
\end{equation}
for all large $k$, where the constant $K$ does not depend on $k$ or on the realization.

\proofstep{Stability}\label{step:rate-exact} For large $k$, the discrete solution satisfies the nodal balances \cref{eq:discrete-problem}, i.e., $\mathcal L^\bullet_{k,\epsilon_k}(\nvu_h,\nvr_h)=-\vf_{\bullet,k}$ on $\setNode\setminus\setNodeD$. The graph operators are linear, and $\setNode\setminus\setNodeD\subset\Omega_{\epsilon_k}$ by \cref{ass:gamma}(b). By \cref{eq:residual}, the error therefore satisfies
\begin{equation}\label{eq:error-equation}
    \sum_{\bullet\in\{\mathrm u,\mathrm r\}}\big|\mathcal L^\bullet_{k,\epsilon_k}(\nvu_h-\nvu^*,\nvr_h-\nvr^*)(\vec x)\big|\le K(\epsilon_k+\lambda_k)
    \qquad\text{for all }\vec x\in\setNode\setminus\setNodeD.
\end{equation}
Since $\uD=\vu^*$ and $\rD=\vr^*$, the error vanishes on $\setNodeD$, and \cref{lem:stability} with $\lambda=K(\epsilon_k+\lambda_k)$ gives \cref{eq:rate} with $C=\frac12(\sqrt{C_\mathrm P}+C_\mathrm P)K$. Finally, $\epsilon_k\ge c(\log k/k)^{1/7}$ implies $\lambda_k\le c^{-7/2}\epsilon_k$.
\end{proof}

\begin{remark}[Constants and rate]\label{rem:rate}
(i) The constant $C_\mathrm P$ stems from the compactness argument for \cref{eq:poincare} and depends on the realization, and so does $C$ in \cref{thm:rate}. The constant $K$ is deterministic.

(ii) The term $\lambda_k$ bounds the sampling error in \cref{cor:pointwise-consistency}. It tends to zero only for $\epsilon_k\gg(\log k/k)^{1/5}$, the consistency regime of \cref{rem:scaling}. For $\epsilon_k=c(\log k/k)^\alpha$ with $1/7\le\alpha<1/5$, we have $\lambda_k=c^{-5/2}(\epsilon_k/c)^{1/(2\alpha)-5/2}$, so the bound in \cref{eq:rate} is of order $\epsilon_k^{1/(2\alpha)-5/2}$; the exponent runs from $0$ at $\alpha=1/5$ to $1$ at $\alpha=1/7$.  

(iii) If $\vu^*,\vr^*\in\mathcal C^4(\overline\Omega;\R^3)$ and $\vf_\mathrm u,\vf_\mathrm r\in\mathcal C^2(\overline\Omega;\R^3)$, and if $\rho$ and $\psi$ are as in \cref{rem:higher-order}, then the terms of order $\epsilon_k$ in \cref{eq:residual} cancel by symmetry, and \cref{eq:rate} holds with $\epsilon_k^2$ in place of $\epsilon_k$.

(iv) The term $\lambda_k$ in \cref{eq:rate} is not expected to be sharp: \cref{lem:stability} uses only the maximum of the residual \cref{eq:residual}, and by \cref{thm:main,lem:nodal} the $L^2(\nu_k)$ error tends to zero under \cref{eq:scaling} even if $\lambda_k$ does not.
\end{remark}

\section{Numerical experiments}\label{sec:numerics}
All experiments use the kernel $\eta=\mathds 1_{[0,1]}$ and the fiber laws \cref{eq:fiber-laws}. Unless stated otherwise, $(c_{\mathrm a},c_{\mathrm s},c_{\mathrm t},c_{\mathrm b})=(4.0,1.2,1.5,0.8)$, so that all moduli in \cref{eq:eff-fiber} are nonzero. We solve the discrete problems \cref{eq:discrete-min-problem} by matrix-free block-Jacobi preconditioned conjugate gradients.

\subsection{Pointwise consistency: variance, bias, and scaling}\label{sec:num-consistency}

We set $\psi\equiv1$ (so $\bar\psi\equiv4\pi$) and sample nodes on $\Omega=(0,1)^3$ from the density $\rho(\vec x)=1+0.3\cos(\pi x_1)$.
We evaluate the graph, nonlocal, and local operators on the smooth superposition of three oblique plane waves
\begin{equation}\label{eq:manufactured-fields}
\vu_{\mathrm{pw}}(\vec x)\coloneqq\sum_{m=1}^{3}\vec a_m^{\mathrm u}\sin\big(\vec k_m^{\mathrm u}\cdot\vec x+\phi_m^{\mathrm u}\big),
\end{equation}
and likewise $\vr_{\mathrm{pw}}$ with $\vec a_m^{\mathrm r}$, $\vec k_m^{\mathrm r}$ and $\phi_m^{\mathrm r}$; see \cref{tab:plane-wave-params} for the parameters.

\begin{table}[ht]
    \centering
    \small
    \setlength{\tabcolsep}{3pt}
    \begin{tabular}{@{}c ccr ccr@{}}
        \toprule
        $m$ & $\vec a_m^{\mathrm u}$ & $\vec k_m^{\mathrm u}$ & $\phi_m^{\mathrm u}$ & $\vec a_m^{\mathrm r}$ & $\vec k_m^{\mathrm r}$ & $\phi_m^{\mathrm r}$\\
        \midrule
        $1$ & $(0.22,-0.14,0.18)$ & $(2.1,1.4,-1.7)$ & $0.35$ & $(-0.18,0.21,0.13)$ & $(1.8,-1.5,2.0)$ & $-0.28$\\
        $2$ & $(-0.15,0.25,0.10)$ & $(-1.3,2.3,1.5)$ & $-0.42$ & $(0.16,-0.19,0.22)$ & $(2.2,1.3,-1.6)$ & $0.64$\\
        $3$ & $(0.12,0.16,-0.20)$ & $(1.6,-1.8,2.2)$ & $0.71$ & $(0.14,0.12,-0.17)$ & $(-1.4,2.1,1.9)$ & $-0.51$\\
        \bottomrule
    \end{tabular}
    \caption{Parameters of the plane-wave test fields in \cref{eq:manufactured-fields}.}
    \label{tab:plane-wave-params}
\end{table}

\begin{figure}[htbp]
    \centering
    \begin{minipage}{\textwidth}
        \centering
        \begin{subfigure}[t]{0.48\textwidth}
            \centering
            \includegraphics[width=\textwidth]{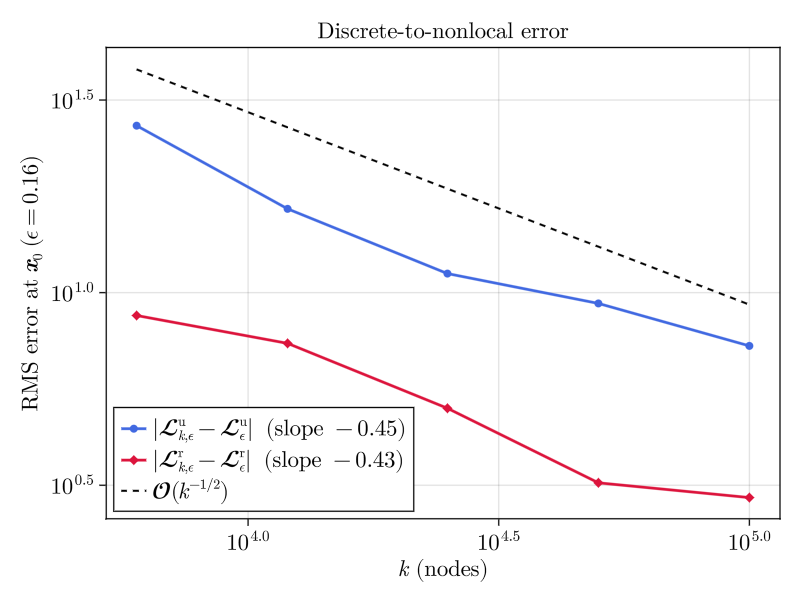}
            \caption{Sampling error at $\vec x_0$.}
            \label{fig:img1}
        \end{subfigure}
        \hfill
        \begin{subfigure}[t]{0.48\textwidth}
            \centering
            \includegraphics[width=\textwidth]{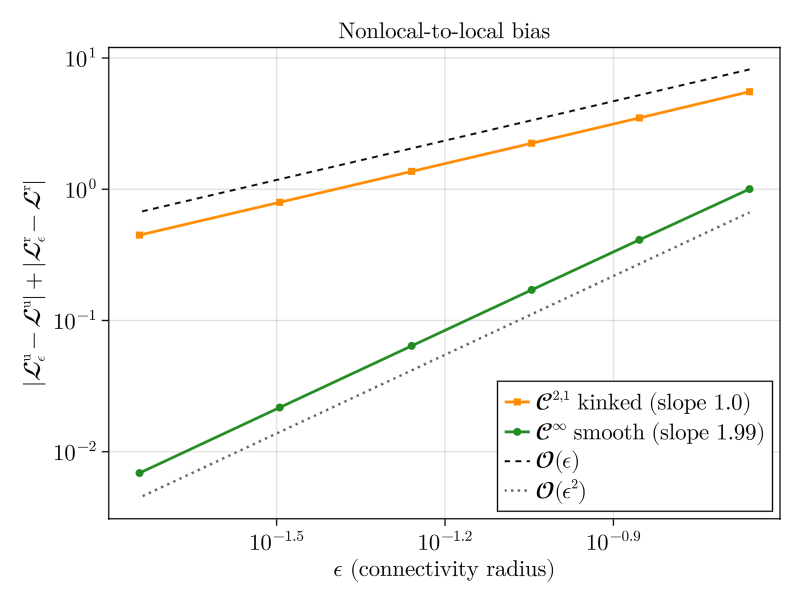}
            \caption{Bias at $\vec x_0$.}
            \label{fig:img2}
        \end{subfigure}

        \vspace{0.5em}

        \begin{subfigure}[b]{0.75\textwidth}
            \centering
            \includegraphics[width=\textwidth]{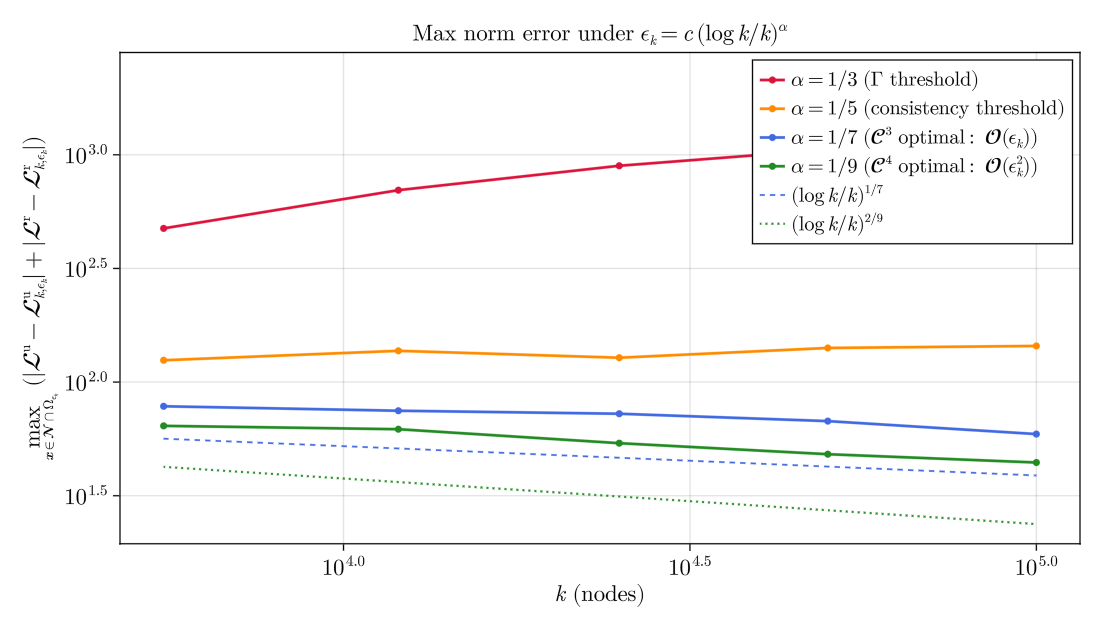}
            \caption{Max-norm operator error for $\epsilon_k=c(\log k/k)^\alpha$.}
            \label{fig:img3}
        \end{subfigure}
    \end{minipage}
    \caption{Consistency tests for $(\vu_{\mathrm{pw}},\vr_{\mathrm{pw}})$; the field arguments are omitted in the plot labels.}
    \label{fig:num-consistency}
\end{figure}

The consistency bound in \cref{cor:pointwise-consistency} splits the operator error into a random sampling error (\cref{lem:discrete-to-nonlocal}) and a deterministic bias (\cref{lem:nonlocal-to-local}). \Cref{fig:num-consistency} shows both at the center $\vec x_0=(0.5,0.5,0.5)$ and combined over all interior nodes.

For \cref{fig:img1}, we fix $\epsilon=0.16$ and one node at $\vec x_0$, sample the other $k-1$ nodes, and compare $\mathcal L^\bullet_{k,\epsilon}$ at $\vec x_0$ with a high-order quadrature of $\mathcal L^\bullet_\epsilon$. Over $24$ realizations, the root-mean-square errors decay close to the Monte Carlo rate $k^{-1/2}$.

\Cref{fig:img2} shows the bias, i.e., the difference between $\mathcal L^\bullet_\epsilon$ and
$\mathcal L^\bullet$ at $\vec x_0$, for $\epsilon\in[0.018,0.22]$. For the smooth field $(\vu_{\mathrm{pw}},\vr_{\mathrm{pw}})$, the error decays at the second-order rate $\mathcal O(\epsilon^2)$ (empirical slope $1.99$), as predicted by \cref{rem:higher-order} for $\mathcal C^4$ fields.
To show that the first-order rate for $\mathcal C^{2,1}$ fields in \cref{rem:higher-order} is sharp, we add $p\,\vec e_1$ to $\vu_{\mathrm{pw}}$ and $p\,\vec e_2$ to $\vr_{\mathrm{pw}}$, where $p(\vec x)\coloneqq2.5\max(x_1-0.5,0)^3$. Since $p$ vanishes to second order at $\vec x_0$, the local operators there are unchanged, but the fields are only $\mathcal C^{2,1}$, and the rate drops to $\mathcal O(\epsilon)$ (empirical slope $1.0$).

In \cref{fig:img3}, the connectivity radius is coupled to the sample size, $\epsilon_k=c(\log k/k)^\alpha$ with $c\in\{0.90,0.62,0.50,0.43\}$ for $\alpha\in\{1/3,1/5,1/7,1/9\}$. This shows the trade-off in \cref{cor:pointwise-consistency}: a smaller $\epsilon_k$ reduces the bias but leaves fewer neighbors and thus increases the sampling error. We plot the left-hand side of the estimate in \cref{cor:pointwise-consistency} for $(\vu_{\mathrm{pw}},\vr_{\mathrm{pw}})$, averaged over $10$ realizations; for scale, $\max_{\vec x\in\Omega}(|\mathcal L^{\mathrm u}|+|\mathcal L^{\mathrm r}|)\approx 108$. The error grows at the $\Gamma$-convergence threshold $\alpha=1/3$ and stagnates at the consistency threshold $\alpha=1/5$. It decays for $\alpha=1/7$ and $\alpha=1/9$, which balance the sampling error against the $\mathcal O(\epsilon_k)$ bias (\cref{rem:scaling}) and the $\mathcal O(\epsilon_k^2)$ bias of $\mathcal C^4$ fields (\cref{rem:higher-order}), with slopes $-0.09$ and $-0.14$. These are shallower than those of $(\log k/k)^{1/7}$ and $(\log k/k)^{2/9}$, since over this range of $k$ the sampling error still dominates and the number of interior nodes in $\Omega_{\epsilon_k}$ grows quickly as $\epsilon_k$ shrinks.

\subsection{Convergence of energies and minimizers}\label{sec:num-gamma}

Keeping the domain, density $\rho$, and fields $(\vu^*,\vr^*)=(\vu_{\mathrm{pw}},\vr_{\mathrm{pw}})$ from \cref{sec:num-consistency}, we form a manufactured boundary value problem for \cref{eq:limit-problem} by taking $(\uD,\rD)=(\vu^*,\vr^*)$ and prescribing the loads $\vf_\bullet\coloneqq -(4\pi\rho)^{-1}\mathcal L^\bullet(\vu^*,\vr^*)$ (\cref{rem:main}), integrated edgewise by two-point Gauss--Legendre quadrature. Since the lifts of $(\nvu^*,\nvr^*)$ converge uniformly to $(\vu^*,\vr^*)$ (\cref{lem:nodal}), \cref{eq:pushforward} and \cref{prop:TL2} imply that the discrete solutions converge in $TL^2$ once $\|\nvu_h-\nvu^*\|_{L^2(\nu_k)}$ and $\|\nvr_h-\nvr^*\|_{L^2(\nu_k)}$ tend to zero.

\begin{figure}[ht]
    \centering
    \includegraphics[width=\linewidth]{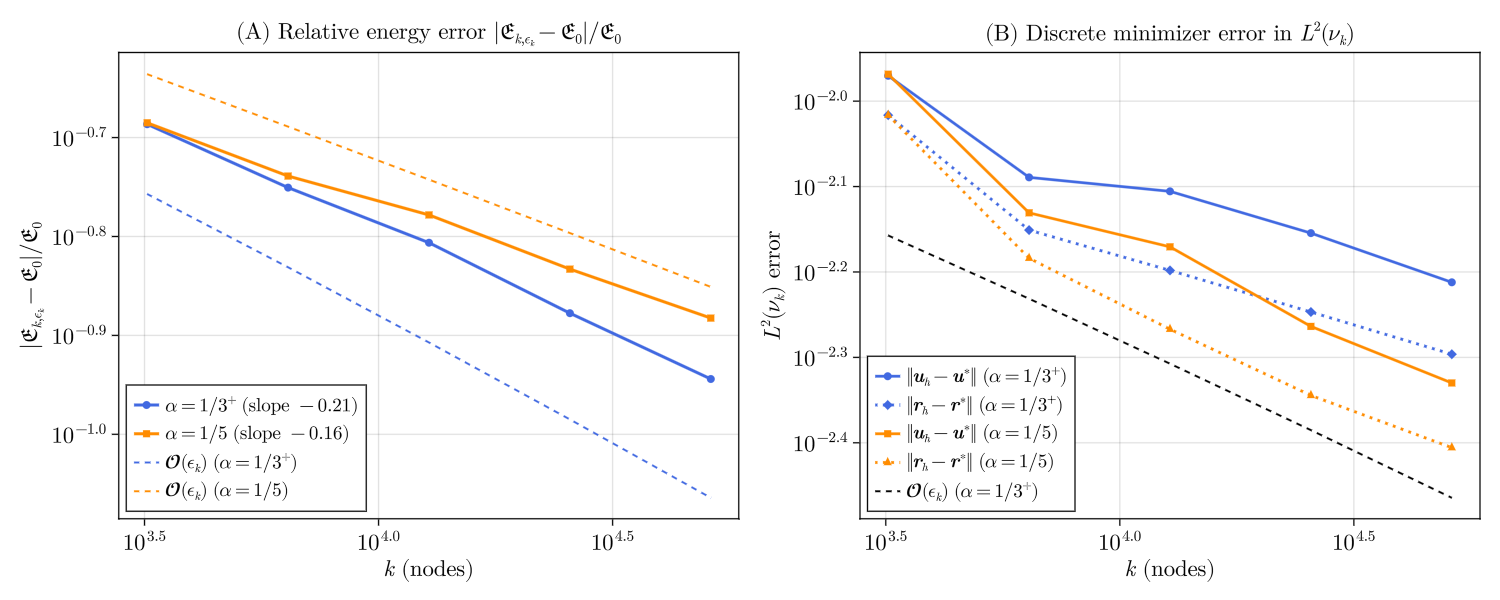}
    \caption{Convergence of the discrete solutions on a single nested realization for $k\in\{3\,200,\ldots,51\,200\}$ in the two sparse regimes labeled $\alpha=1/3^+$ and $\alpha=1/5$. (A)~Relative error of the energy $\mathfrak E_{k,\epsilon_k}(\nvu_h,\nvr_h)$ with respect to $\mathfrak E_0(\vu^*,\vr^*)$, with $\mathcal O(\epsilon_k)$ reference lines for both regimes. (B)~Errors of $\nvu_h$ and $\nvr_h$ in $L^2(\nu_k)$, with an $\mathcal O(\epsilon_k)$ reference line for the $\alpha=1/3^+$ curve.}
    \label{fig:num-minimizers}
\end{figure}

For \cref{fig:num-minimizers}, we solve \cref{eq:discrete-min-problem} to relative residual $10^{-10}$ along a single nested sequence of i.i.d.\ point clouds with $k=3\,200\cdot2^j$, $j=0,\ldots,4$. We consider two sparse regimes. The first, $\epsilon_k=0.50(\log k)^{0.4}(\log k/k)^{1/3}$, labeled $\alpha=1/3^+$, satisfies the scaling \cref{eq:scaling} but lies below the consistency threshold of \cref{rem:scaling}. The second, $\epsilon_k=0.52(\log k/k)^{1/5}$ ($\alpha=1/5$), lies at this threshold. Both radii are about $0.16$ at $k=3\,200$ and decrease to $0.08$ and $0.10$.
Although the max-norm operator error does not decay for $\alpha=1/3$ and $\alpha=1/5$ (\cref{fig:img3}), the relative energy error (\cref{fig:num-minimizers}A) decreases from $21\%$ to $11\%$ and $13\%$ (empirical slopes $-0.21$ and $-0.16$) and follows the $\mathcal O(\epsilon_k)$ reference lines. It is dominated by the boundary layer: nodes within distance $\epsilon_k$ of the faces of $(0,1)^3$ have incomplete neighborhoods, which lowers the discrete energy relative to $\mathfrak E_0(\vu^*,\vr^*)\approx9.40$ by a fraction of order $\epsilon_k$.

The $L^2(\nu_k)$ errors of the solutions (\cref{fig:num-minimizers}B) decrease from about $3.3\%$--$3.4\%$ to at most $2.0\%$ ($\alpha=1/3^+$) and $1.5\%$ ($\alpha=1/5$), relative to $\|\vu^*\|_{L^2(\nu)}\approx0.31$ and $\|\vr^*\|_{L^2(\nu)}\approx0.30$. The error vanishes on the Dirichlet collar $\setNodeDir$, which shrinks from $67\%$ of the nodes to $39\%$ and $47\%$. This flattens the decay: on the free nodes $\setNode\setminus\setNodeDir$, the slopes for $\nvu_h$ are $-0.29$ and $-0.37$ instead of $-0.18$ and $-0.29$. In both regimes, $\lambda_k$ in \cref{thm:rate} does not tend to zero; nevertheless, the energies and minimizers converge, as predicted by \cref{thm:main}.

\subsection{Layered anisotropic bar: setup and continuum limit}\label{sec:num-layered-bar}

To illustrate the effect of a spatially varying orientation weight, we consider the axial extension of a two-ply bar $\Omega=(0,L_1)\times(0,L_2)\times(0,L_3)$ with $L_1=2.0$, $L_2=0.50$, and $L_3=0.32$. The nodes are sampled uniformly, $\rho\equiv 1/|\Omega|$, and there are no loads, $\vf_{\mathrm u}=\vf_{\mathrm r}=\vec 0$.
Each edge $\edge$ is weighted by the quadratic orientation density
\begin{equation}\label{eq:layered-psi}
    \psi(\vec x,\vec i)\coloneqq\vec i^\top\vec A\big(\theta(x_3)\big)\,\vec i,
    \qquad
    \vec A(\theta)\coloneqq\vec R_3(\theta)\operatorname{diag}(1+\delta,\,1-\delta,\,1)\,\vec R_3(\theta)^\top,
\end{equation}
where $\vec R_3(\theta)$ denotes rotation by angle $\theta$ in the $(x_1,x_2)$-plane and $\delta=0.85$ controls the degree of planar anisotropy. Since $\operatorname{tr}\vec A(\theta)=3$, \cref{eq:sphere-moments} gives $\bar\psi(\vec x)\equiv 4\pi$, so $\psi$ only redistributes fibers among directions; see \cref{sec:geometry}. To keep $\psi$ continuous while modeling an antisymmetric $[+\pi/4\,/\,{-\pi/4}]$ two-ply laminate, we vary the preferred fiber angle smoothly across the midplane $x_3=L_3/2$,
\begin{equation}\label{eq:ply-angle}
    \theta(x_3) \coloneqq \frac{\pi}{4}\tanh \Big(\frac{x_3 - L_3/2}{w_{\mathrm{ply}}}\Big),
    \qquad w_{\mathrm{ply}} = 0.025,
\end{equation}
so that fibers align predominantly along $+\pi/4$ in the upper ply ($x_3>L_3/2$) and along $-\pi/4$ in the lower ply ($x_3<L_3/2$).

\begin{figure}[ht]
    \centering
    \includegraphics[width=\linewidth]{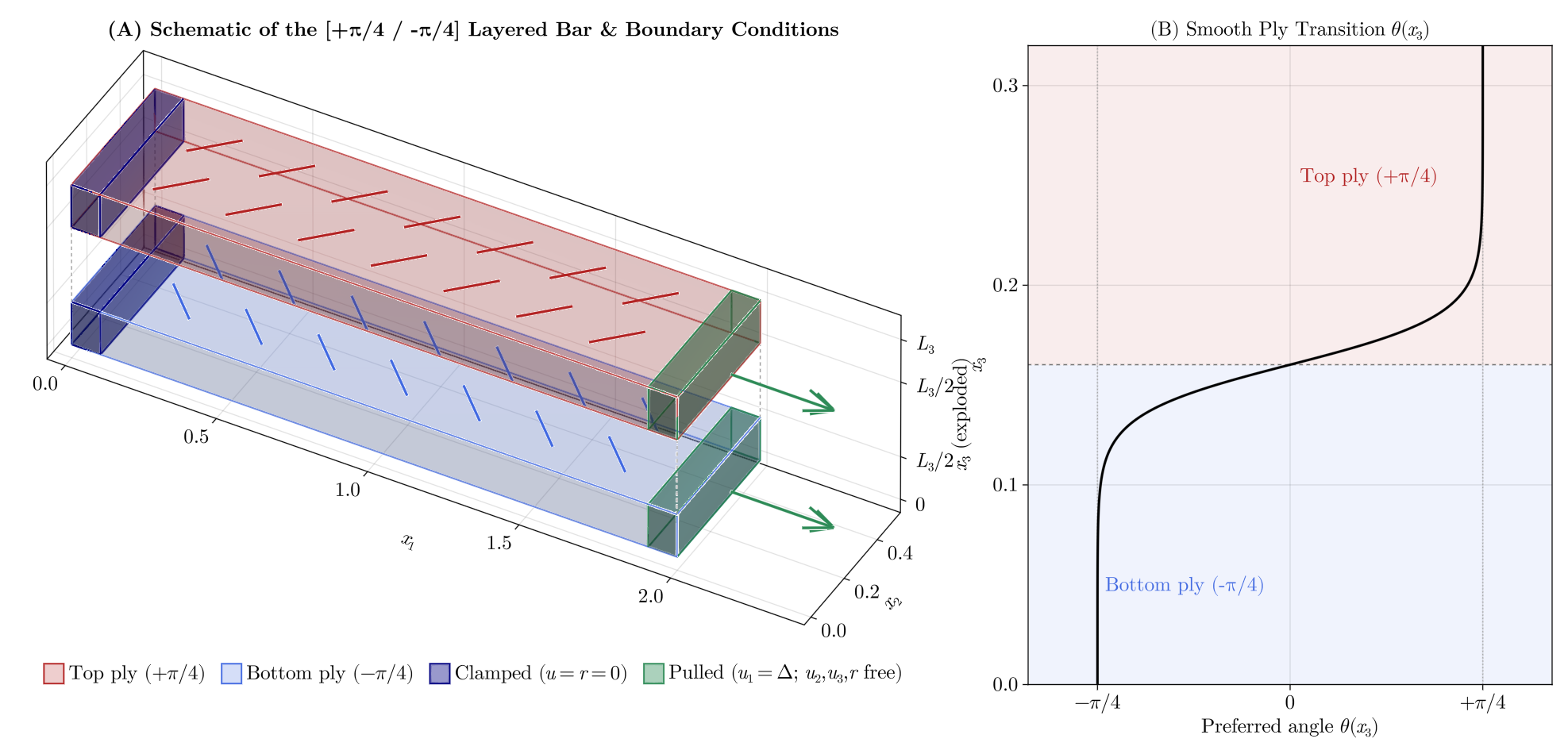}
    \caption{Setup for the layered anisotropic bar. (A)~Plies and Dirichlet collars: the left collar (navy) is clamped, and the right collar (green) is pulled axially. (B)~Fiber angle $\theta(x_3)$ from \cref{eq:ply-angle}.}
    \label{fig:num-layered-init}
\end{figure}

On the discrete network, we impose mixed boundary conditions; see \cref{fig:num-layered-init}. We clamp the left collar $x_1\le\epsilon_k$, i.e., $\uD=\rD=\vec 0$, and apply a pure axial pull $u_{\mathrm D,1}=\Delta=0.25$ on the right collar $x_1\ge L_1-\epsilon_k$. There, the transverse displacements $(u_2,u_3)$ and the rotations $\vr$ remain free, and no conditions are imposed on the lateral faces. By \cref{rem:mixed}, the convergence in \cref{thm:main} carries over to this setup with traction-free lateral faces.

To obtain a continuum reference solution, we solve the corresponding heterogeneous, anisotropic linear Cosserat boundary value problem.  Since $\vf_{\mathrm u}=\vf_{\mathrm r}=\vec 0$, the limit problem \cref{eq:limit-problem} minimizes the local energy \cref{eq:local-energy-def}. With $\rho\equiv 1/|\Omega|$ and $\vec G=\nabla\vu-[\vr]_\times$ as in \cref{ex:fabric}, it reads
\begin{equation}\label{eq:cosserat-bar-energy}
    \mathfrak E_0(\vu,\vr)
    = \frac{1}{2|\Omega|^2}\int_\Omega \Big(\vec N(\vu,\vr)\mathbin{:}\vec G + \vec M(\vr)\mathbin{:}\nabla\vr\Big)\,\mathrm d\vec x,
\end{equation}
where the constant prefactor does not affect the minimizer. We minimize over $(\vu,\vr)\in H^1(\Omega;\R^3)^2$ subject to the zero-collar limit of the end conditions,
\begin{equation}\label{eq:cosserat-bar-bcs}
    \vu = \vr = \vec 0 \quad\text{on } \{x_1 = 0\},
    \qquad u_1 = \Delta \quad\text{on } \{x_1 = L_1\}.
\end{equation}
The components $(u_2,u_3)$ and $\vr$ on $\{x_1=L_1\}$ and all components on the lateral faces remain free, which gives homogeneous force- and couple-traction conditions.

For the fiber laws \cref{eq:fiber-laws} and the quadratic orientation density \cref{eq:layered-psi}, the spherical moment identities up to sixth order turn \cref{eq:eff-stresses} into closed-form expressions in $\vec A(\theta(x_3))$, so no quadrature over $\mathbb S^2$ is needed; for $\vec A\equiv\vec I$, they reduce to \cref{eq:eff-fiber}.

We discretize \cref{eq:cosserat-bar-energy,eq:cosserat-bar-bcs} with conforming trilinear ($\mathbb Q_1$) finite elements for $\vu$ and $\vr$ on a $32\times10\times14$ mesh and solve the resulting symmetric positive definite system by Cholesky factorization. The mesh resolves the ply transition width $w_{\mathrm{ply}}$ and the smallest Cosserat length $\ell_{\mathrm c}\approx0.12$ below. The comparison in \cref{sec:num-cosserat-fem} thus contains three errors: the finite element error of the reference, the solver error for the network, and the distance between the discrete and the continuum solution at finite $k$, for which \cref{thm:main} gives no rate.

\subsection{Extension--twist coupling and convergence}\label{sec:num-cosserat-fem}

Under axial tension, the two plies tend to shear in opposite directions, which produces a twisting couple about the $x_1$-axis but no net bending. To study how the rotational fiber stiffness affects this response, we fix $(c_{\mathrm a},c_{\mathrm s})=(4.0,1.2)$ and set $(c_{\mathrm t},c_{\mathrm b})=\gamma_{\mathrm r}\,(1.5,0.8)$ for $\gamma_{\mathrm r}\in\{0.025,0.20,1.00\}$. In terms of the isotropic Cosserat moduli \cref{eq:eff-fiber}, this corresponds to the Cosserat lengths
\begin{equation}\label{eq:cosserat-length}
    \ell_{\mathrm c} \coloneqq \sqrt{\frac{\beta_3(\mu_2+\mu_3)}{4\mu_2\mu_3}} \in \{0.12,\,0.34,\,0.77\},
\end{equation}
which sweep from well below to well above the bar thickness $L_3=0.32$. 
The networks have
$k\in\{500,\,1\,000,\,10\,000\}$ nodes and radius $\epsilon_k = 0.52(\log k/k)^{1/4}$, i.e.,
$\epsilon_k\approx 0.17,\,0.15,\,0.09$. 
This scaling lies in the sparse $\Gamma$-convergence regime $(\log k/k)^{1/3}\ll\epsilon_k\ll(\log k/k)^{1/5}$, cf.~\cref{eq:scaling}, where pointwise operator consistency (\cref{sec:num-consistency}) does not hold.

\begin{figure}[t]
\centering
\includegraphics[width=0.49\linewidth]{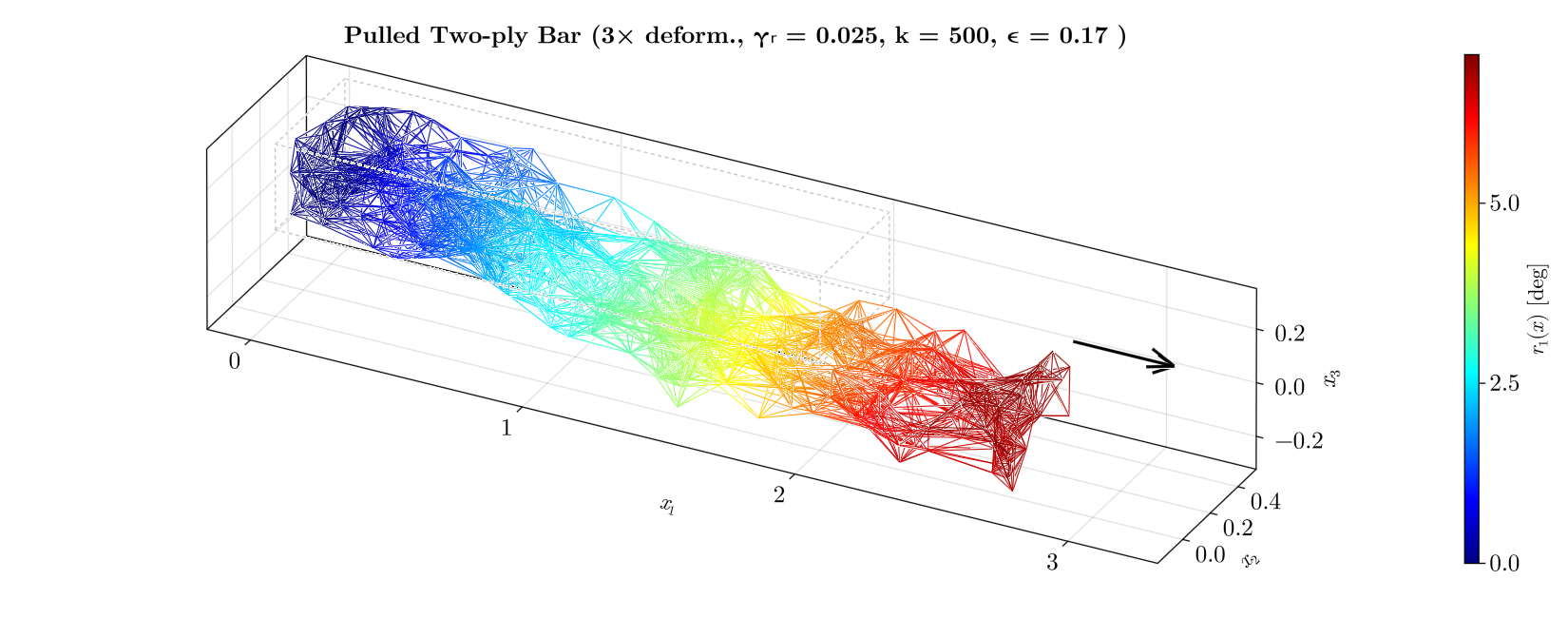}\hfill
\includegraphics[width=0.49\linewidth]{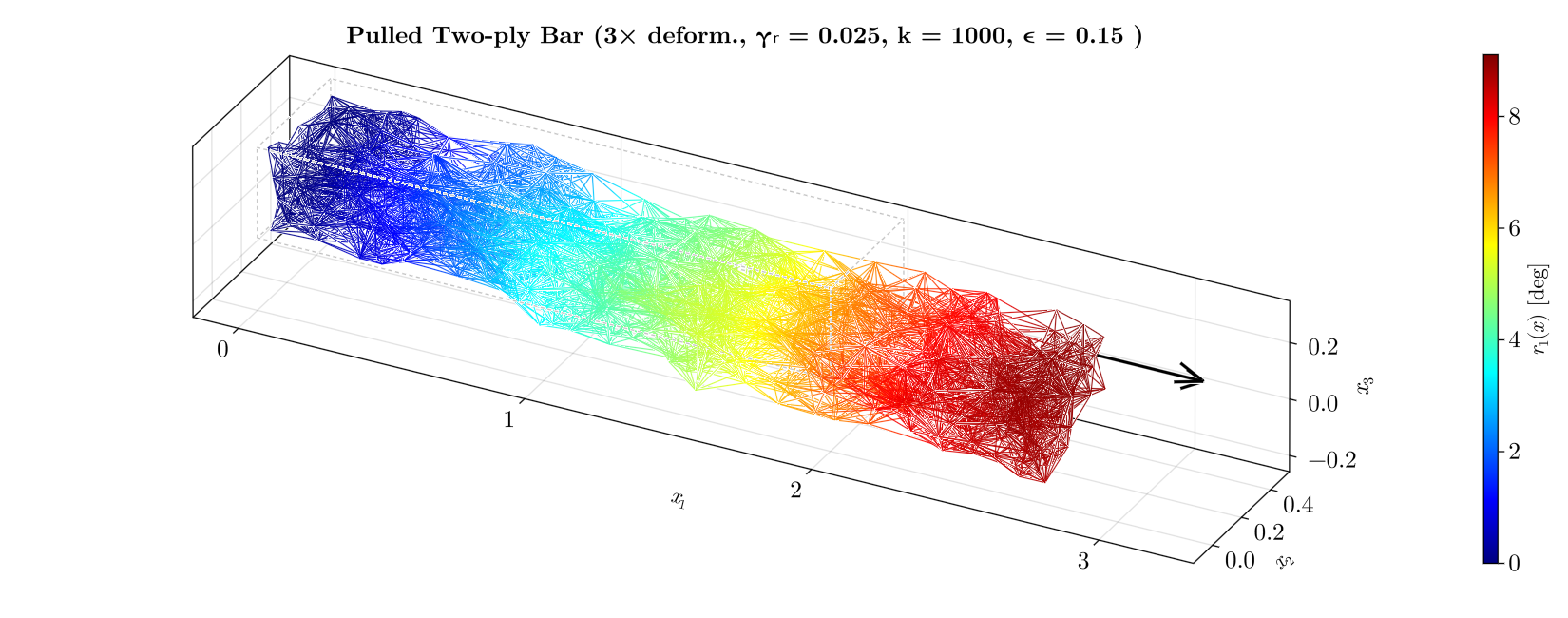}\\[2pt]
\includegraphics[width=0.49\linewidth]{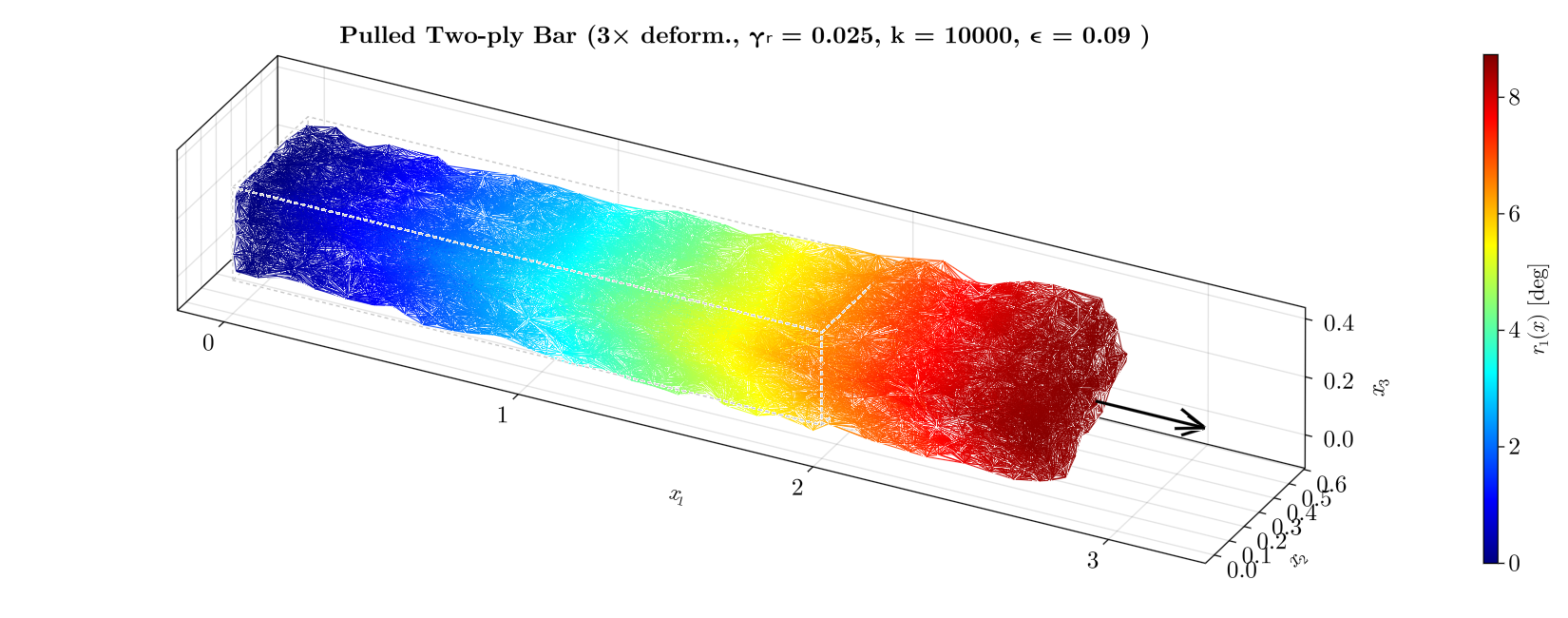}\hfill
\includegraphics[width=0.49\linewidth]{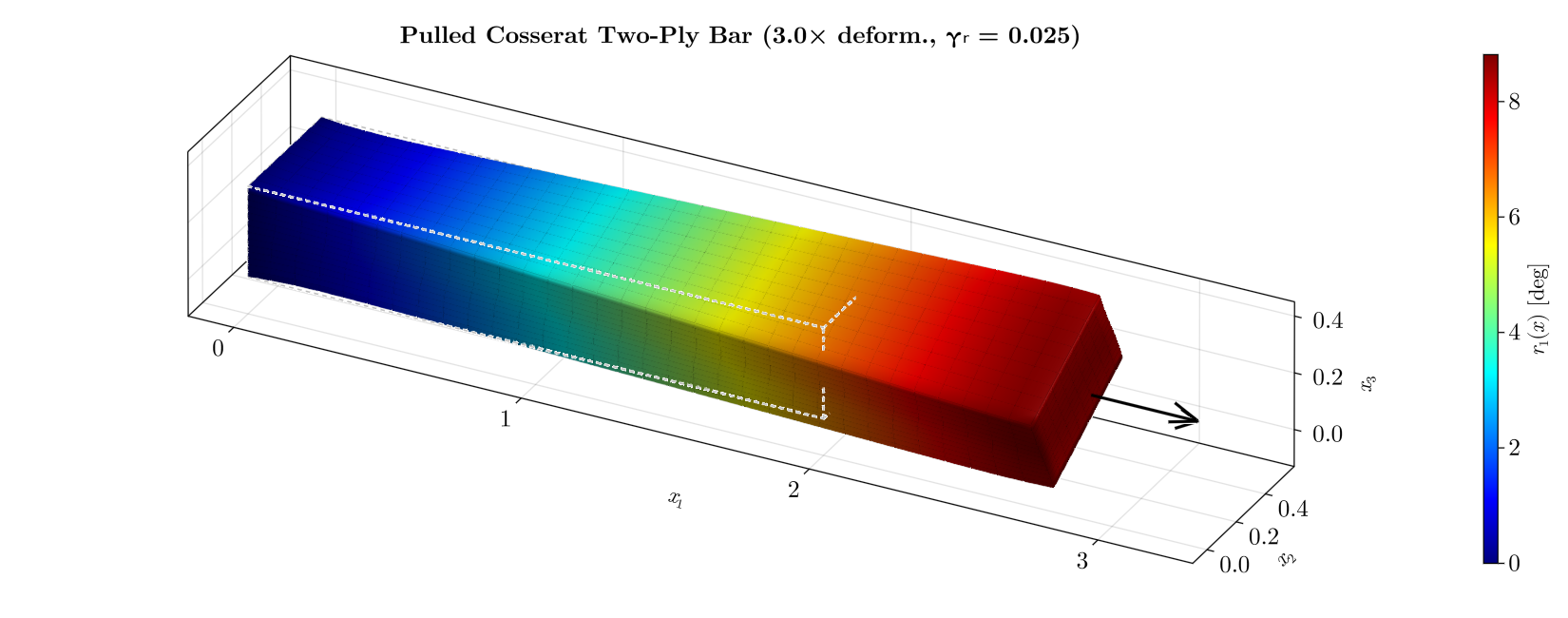}
\caption{Deformed bar for $\gamma_{\mathrm r}=0.025$, colored by the axial microrotation $r_1$ in degrees; dashed boxes: undeformed domain. Top: networks with $k=500$ and $1\,000$. Bottom: $k=10\,000$ and the continuum limit (FEM). Displacements are scaled by $3$.}
\label{fig:num-layered-twist}
\end{figure}
\Cref{fig:num-layered-twist} shows the deformed bar for $\gamma_{\mathrm r}=0.025$. Even at $k=500$, the network reproduces the extension--twist deformation qualitatively, though with visible irregularity and a lower tip twist. As $k$ increases, the deformation and the axial microrotation become smoother and approach the continuum limit.

\begin{figure}[t]
\centering
\includegraphics[width=.9\linewidth]{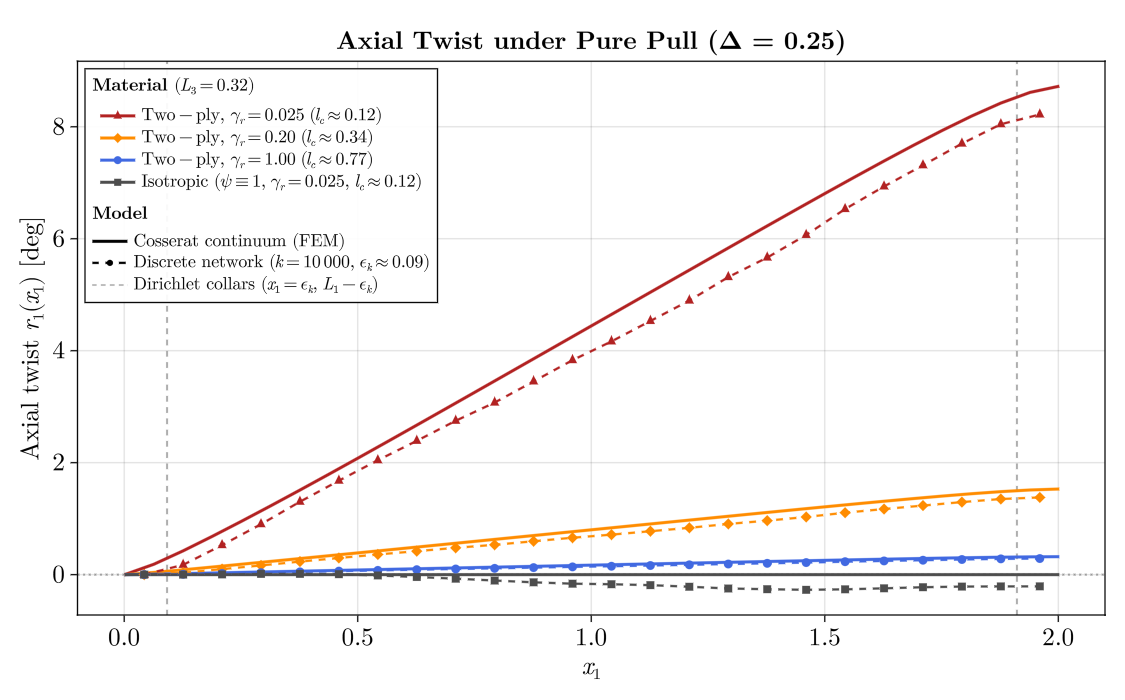}
\caption{Cross-sectional mean of the axial microrotation $r_1(x_1)$ in degrees for $\gamma_{\mathrm r}\in\{0.025,0.20,1.00\}$ and for the isotropic reference. Solid curves: continuum limit (FEM); dashed curves with markers: discrete network ($k=10\,000$). Vertical dashed lines mark the collar boundaries $x_1=\epsilon_k$ and $x_1=L_1-\epsilon_k$ for $k=10\,000$.}
\label{fig:axial_twist_comp}
\end{figure}

\Cref{fig:axial_twist_comp} compares the cross-sectional mean of the axial microrotation $r_1(x_1)$ on the finest network ($k=10\,000$, binned into $24$ axial slices) with the Cosserat continuum limit for all three values of $\gamma_{\mathrm r}$. The isotropic reference ($\psi\equiv 1$, $\gamma_{\mathrm r}=0.025$) shows no extension--twist coupling: the mean of $r_1$ vanishes in the continuum limit and stays within $\pm 0.3^\circ$ on the network, where the random sample breaks the symmetry. By contrast, the $[+\pi/4\,/\,{-\pi/4}]$ laminate twists nearly linearly along the free span. At $\gamma_{\mathrm r}=0.025$ ($\ell_{\mathrm c}\approx 0.12 < L_3$), the twist at the pulled end is about $8.2^\circ$ on the network and $8.7^\circ$ in the continuum limit. For $\gamma_{\mathrm r}=0.20$ and $1.00$ ($\ell_{\mathrm c}\approx 0.34$ and $0.77$), it drops to about $1.4^\circ$ and $0.3^\circ$ (continuum limit: $1.5^\circ$ and $0.3^\circ$), because the couple stresses add torsional rigidity, which resists the extension-induced twist.
The tip twist of the finest network is about $6\%$ below the zero-collar continuum limit. We attribute this to geometric and sampling effects at finite $\epsilon_k$, since $\epsilon_k\approx 0.09$ is still a sizable fraction of the bar thickness $L_3=0.32$ and exceeds three times the ply transition width $w_{\mathrm{ply}}=0.025$. Three effects reduce the measured tip twist. First, the clamped end collar ($x_1\le\epsilon_k$) shortens the effective free span. Second, beams of length up to $\epsilon_k$ bridge the midplane $x_3=L_3/2$ and smooth the antisymmetric ply jump, and neighborhoods near the traction-free lateral faces are incomplete. Third, the rightmost of the $24$ axial bins is centered at $x_1\approx 1.96$ rather than at the end face $x_1=L_1$.

\section*{Acknowledgements} 

Parts of this work were conducted during the authors’ stay at the Hausdorff Research Institute for Mathematics funded by the Deutsche Forschungsgemeinschaft (DFG, German Research Foundation) under Germany's Excellence Strategy – EXC-2047/2 – 390685813.
We are grateful to Leon Bungert (University of Würzburg) for fruitful discussions during this stay and for valuable comments on the manuscript. We also thank Andreas Rupp (Saarland University) for stimulating discussions on the broader topic of this work.

\begin{sloppypar}
M.~Hauck acknowledges funding from the Deut\-sche For\-schungs\-ge\-mein\-schaft (DFG, German Research Foundation) -- Project-ID 258734477 -- SFB 1173.
A.~M\aa lqvist and L.~Swoboda acknowledge funding from the Swedish Research Council (VR) -- Project-ID 2023-03258.
L.~Swoboda acknowledges a travel grant from the G.~S.~Magnuson Foundation of the Royal Swedish Academy of Sciences (KVA) and a grant from Stiftelsen Wilhelm och Martina Lundgren Vetenskapsfond, project no. 2026-GU-5537, which supported research visits during which part of this work was carried out.
J.~Wärnegård has been supported by the Knut and Alice Wallenberg Foundation KAW 2021.0266.

Claude AI assisted throughout this work, to different extents. 
In \cref{sec:gamma}, it proposed proof strategies and first versions of arguments. It also helped verify our consistency analysis, implement the numerical experiments, and draft and edit text. We reviewed, revised, and verified every suggestion and take full responsibility.
\end{sloppypar}

\bibliographystyle{alpha}
\bibliography{bib}

\typeout{get arXiv to do 4 passes: Label(s) may have changed. Rerun}
\end{document}